\documentclass[11pt,reqno]{amsart}
\usepackage[T1]{fontenc}
\usepackage{lmodern}
\usepackage{amsmath,amssymb,amsthm,mathrsfs}
\usepackage{tikz-cd}
\usepackage{microtype}
\usepackage[a4paper,textwidth=15.5cm,textheight=23.7cm]{geometry}
\usepackage[hidelinks]{hyperref}
\newcommand{\Z}{\mathbb Z}
\newcommand{\R}{\mathbb R}
\newcommand{\N}{\mathbb N}
\newcommand{\D}{D}
\newcommand{\pl}[2]{(#1,#2)\text{-pl}}
\newcommand{\RHom}{R\underline{\operatorname{Hom}}}
\DeclareMathOperator{\cofib}{cofib}
\DeclareMathOperator{\fib}{fib}
\DeclareMathOperator{\colim}{colim}
\DeclareMathOperator{\supp}{supp}
\newtheorem{maintheorem}{Theorem}

\newtheorem{theorem}{Theorem}[section]
\newtheorem{lemma}[theorem]{Lemma}
\newtheorem{proposition}[theorem]{Proposition}
\newtheorem{corollary}[theorem]{Corollary}
\theoremstyle{definition}
\newtheorem{definition}[theorem]{Definition}
\theoremstyle{remark}
\newtheorem{remark}[theorem]{Remark}
\numberwithin{equation}{section}
\title[Plasmatic analytic rings]{Plasmatic analytic rings and light liquid vector spaces}
\author{Yingdi Qin}
\address{Shanghai Institute for Mathematics and Interdisciplinary Sciences
(SIMIS), Shanghai 200433, China}
\address{Postdoctoral Station, Research Institute of Intelligent Complex
Systems, Fudan University, Shanghai 200433, China}
\email{yqin@simis.cn}
\date{October 11, 2026}
\hypersetup{pdftitle={Plasmatic analytic rings and light liquid vector spaces},
 pdfauthor={Yingdi Qin},
 pdfsubject={Plasmatic completion and light liquid real vector spaces},
 pdfkeywords={plasmatic, condensed mathematics, analytic rings, controlled resolution}}
\begin{document}
\begin{abstract}
We construct a two-parameter analytic ring by assigning independent
weights to the two branches of a rooted binary tree. We call this ring
plasmatic. Setting one weight to zero recovers the solid and gaseous
structures at suitable values of the other weight. Equal weights give
a characterization of light liquid real vector spaces. For $0<p<1$,
a light condensed real vector space $V$ is light $p$-liquid if and
only if, for every $0<t<2^{-1/p}$, the operator
\[
 (D_t a)_w=a_w-t(a_{w0}+a_{w1})
\]
is invertible on the module of null families in $V$ indexed by the
vertices of the tree. Here $w0$ and $w1$ are the children of $w$.
Section~\ref{sec4:completion} develops a general framework for
computing derived completions of modules over analytic rings.
We prove the characterization by computing the derived completion
that imposes all these invertibility conditions. For every light
profinite set $S$, the Dirac map identifies the completion of
$\R[S]$ with the measure module $M_{<p}(S)$, concentrated in
degree zero.
\end{abstract}
\maketitle

\tableofcontents
\clearpage

\section{Introduction}\label{sec:introduction}

Clausen and Scholze developed the theory of liquid real vector spaces
in heavy condensed mathematics~\cite{AG}. In light condensed mathematics,
their solid and gaseous completeness conditions can be expressed in
terms of invertibility of operators on null sequences~\cite{AS}.

The starting point for this work was Peter Scholze's March 2024
answer on MathOverflow~\cite{SchMO}. Scholze suggested that one might
similarly characterize light liquid real vector spaces by inverting
suitable endomorphisms of the free module on a null sequence. He
emphasized the difficulty of computing the resulting completion functor.

Our approach is to index a null sequence by the vertices of the rooted
binary tree. We identify each vertex with a finite word $w$ in the
alphabet $\{0,1\}$, so its two children are $w0$ and $w1$. For
$0<c<1/2$, we consider the difference operator
\[
 (D_c a)_w=a_w-c(a_{w0}+a_{w1}).
\]
Requiring $D_c$ to act invertibly on null families defines the
$(c,c)$-plasmatic structure $\R^{\pl{c}{c}}$.

Giving the two branches independent weights $q_0$ and $q_1$ leads
to the \emph{universal plasmatic analytic ring}
\[
 \Z[q_0,q_1]^{\pl{q_0}{q_1}}.
\]
Setting $q_1=0$ recovers the unary construction, with $q_0=1$ giving
solid integers and $q_0=1/2$ over $\R$ or $\mathbb C$ giving gaseous
real or complex vector spaces. All our constructions take place in
light condensed mathematics.

Our main result computes the completion of free real modules when
we require $D_{c'}$ to be invertible for every $0<c'<c$. The critical
exponent $p$ reflects the branching of the tree. At depth $n$ there
are $2^n$ vertices of weight $c^n$, so the sum of the $p$th powers
of their weights is $(2c^p)^n$.

\begin{maintheorem}\label{thm:main}
Let $0<c<1/2$, and let $0<p<1$ satisfy $2c^p=1$.
The compatible family of plasmatic structures defines an analytic
ring $\R^{<c}$ with underlying ring $\R$, whose complete derived
category is
\[
 \D(\R^{<c})
 =\bigcap_{0<c'<c}\D\bigl(\R^{\pl{c'}{c'}}\bigr).
\]
Writing $L_{<c}$ for its derived completion, for every light profinite
set $S$ there is a canonical, functorial equivalence
\[
 L_{<c}(\R[S])\simeq M_{<p}(S),
\]
with the right-hand side concentrated in degree zero.
\end{maintheorem}

Here $M_{<p}(S)$ is the measure module defined in
Section~\ref{sec:real-completion}. Theorem~\ref{thm:main} gives the
operator characterization that motivated this work. In analogy with
\cite[Theorem~6.5(2)]{AG}, we call a light condensed real vector space
$V$ \emph{light $p$-liquid} if every map of light condensed sets
$S\to V$ from a light profinite set extends uniquely along the Dirac
map to a morphism of light condensed real vector spaces
$M_{<p}(S)\to V$. By Corollary~\ref{cor5:light-liquid},
\emph{$V$ is light $p$-liquid if and only if $D_t$ acts invertibly
on the module of null families in $V$ for every $0<t<c$}.

For finite-dimensional, Hausdorff, second-countable smooth manifolds
$M$ and $N$ and every $0<c<1/2$, we have also established the following
tensor product formula, a self-contained proof of which will appear
in a sequel.
\[
 C^\infty(M)\otimes_{\R^{\pl{c}{c}}}^{L}C^\infty(N)
 \simeq C^\infty(M\times N).
\]

Section~2 recalls light condensed mathematics and analytic rings.
Section~3 constructs plasmatic analytic rings, proves their basic
properties and specializations, and forms the intersection structure.

Our main motivation in Section~\ref{sec4:completion} is to compute
derived completions of modules over analytic rings. To this end, we
develop a general framework for computing completions in stable
$\infty$-categories. Given an
adjunction between presentable stable $\infty$-categories whose right
adjoint preserves sequential colimits, we construct the associated
completion by iterating the cofiber of the counit. For a pointed
object, we give a lifting criterion on a resolution for proving that
a map becomes an equivalence after completion. A separate tensor
nilpotence criterion determines when the point itself computes
completion. We verify this criterion for the tree operators.
Section~5 applies the lifting criterion to controlled integral
resolutions and uses the resulting comparison to compute the
completed free real modules.

\subsection*{Contributions and use of AI}

The construction of the plasmatic analytic structure in
Section~\ref{sec:plasmatic} is due to the author.

The framework for computing completions in Section~\ref{sec4:completion}
was initially inspired by Clausen and Scholze's lecture series
\emph{Analytic Stacks}~\cite{AS}. It gradually took shape during
discussions between the author and Chris Brav aimed at finding
independent ways to compute solidification and gasification.
The author subsequently refined the framework with the help of GPT.

The controlled resolutions in Section~\ref{sec5c:resolution} and the
lifting data in Section~\ref{sec5c:lifting} are primarily due to GPT.

The author takes full responsibility for the contents of this paper.

\section{Light condensed mathematics and analytic rings}\label{sec:background}

\subsection{The light condensed setting}

A \emph{light profinite set} is a metrizable, totally disconnected
compact Hausdorff space. Equivalently, it is a profinite set with a
countable basis, or an inverse limit of a sequence of finite discrete
sets equipped with the inverse-limit topology. Morphisms between light
profinite sets are continuous maps. We work on the site of these spaces,
with finite jointly surjective families as coverings.

\begin{definition}\label{def:light-condensed-set}
A \emph{light condensed set} is a sheaf of sets on this site.
Concretely, it assigns a set $F(S)$ to each light profinite set $S$,
with restriction maps along continuous maps. It sends finite disjoint
unions to products, including $F(\varnothing)=\{*\}$, and for every
surjection $S'\to S$ the diagram
\[
 F(S)\longrightarrow F(S')\rightrightarrows F(S'\times_S S')
\]
is an equalizer. Thus a family over $S'$ descends uniquely to $S$
precisely when its two restrictions to $S'\times_S S'$ agree.
Morphisms of condensed sets are natural transformations between these
functors.
\end{definition}

For any topological space $X$, its \emph{condensation} is the light
condensed set
\[
 \underline X(S)=C(S,X),
\]
where $C(S,X)$ denotes the set of continuous maps from $S$, with its
profinite topology, to $X$. The sheaf condition
follows because continuous surjections between compact Hausdorff spaces
are quotient maps. Thus $\underline X(*)$ recovers the points of $X$,
while $\underline X(S)$ records continuous families of points parametrized
by $S$.

A space is \emph{sequential} if every subset closed under limits of
convergent sequences is closed; every metrizable space is sequential.
Condensation is fully faithful on sequential spaces: every morphism
$\underline X\to\underline Y$ between their condensations comes from a
unique continuous map $X\to Y$. Indeed, naturality at points determines
the underlying map, and the light profinite test space
$\N\cup\{\infty\}$, the one-point compactification of $\N$, detects
convergent sequences together with their limits. Preserving these
sequences implies continuity when $X$ is sequential.

Write $\operatorname{Top}^{\mathrm{seq}}$ for the category of sequential
topological spaces and $\operatorname{CondSet}$ for the category of
light condensed sets. The preceding construction fits into the adjunction
\cite[Proposition~2.2.4]{RC}
\[
 \begin{tikzcd}[column sep=huge]
 \operatorname{CondSet}
   \arrow[r,shift left=1.5ex,"(-)(*)_{\mathrm{top}}"]
   \arrow[r,phantom,"\perp" description]
   & \operatorname{Top}^{\mathrm{seq}}
     \arrow[l,shift left=1.5ex,"\underline{(-)}"]
 \end{tikzcd}
\]
Here $F(*)_{\mathrm{top}}$ is the set $F(*)$ with the final topology
for all maps $S\to F(*)$ arising from sections in $F(S)$.
It is a quotient of a disjoint union of light profinite spaces, hence
is sequential. The functor $F\mapsto F(*)_{\mathrm{top}}$ is left
adjoint to condensation, which is the fully faithful right adjoint.

\begin{remark}\label{rem:condensation-filtered-colimits}
Condensation preserves all small limits because it is a right adjoint.
However, it need not preserve filtered colimits. For example, let
$K=\{0,1\}^{\N}$ be the Cantor set and let $A$ range over its countable
closed subsets, ordered by inclusion. This is a filtered system, and
$K=\colim_A A$ in $\operatorname{Top}^{\mathrm{seq}}$: every convergent
sequence together with its limit lies in one such $A$, so these subsets
detect the topology of $K$. However, the canonical map
\[
 \colim_A\underline A\longrightarrow\underline K
\]
is not an isomorphism. Indeed, filtered colimits of condensed sets are
computed on each light profinite test space, since the covering families
are finite. On evaluation at $K$, the identity map of $K$ does not come
from the left-hand side: it cannot factor through any countable subset
$A\subseteq K$.
\end{remark}

Light condensed abelian groups, rings, and modules are defined by the
same sheaf condition with the corresponding algebraic structures.
Condensation preserves finite products, so topological groups, rings,
and modules give such objects. We usually omit the underline.
All categories, internal Hom objects, and tensor products in this paper
are light condensed. The heavy condensed liquid theory appears only
in the historical comparison in the introduction.

For a light condensed ring $R$, let $\operatorname{Mod}_{\mathrm{cond}}(R)$ be the abelian
category of condensed $R$-modules. The forgetful functor to condensed
sets has a left adjoint $\mathcal T\mapsto R[\mathcal T]$, the
\emph{free condensed $R$-module} functor. Its adjunction is
\[
 \operatorname{Hom}_R(R[\mathcal T],M)
 \cong\operatorname{Hom}_{\mathrm{cond}}(\mathcal T,\operatorname{oblv}(M)),
\]
where $\operatorname{oblv}(M)$ is the underlying condensed set of $M$.
In other words, every condensed map from $\mathcal T$ to $M$ extends
uniquely to an $R$-linear map from $R[\mathcal T]$.
The free module is obtained by sheafifying
$S\mapsto R(S)[\mathcal T(S)]$, where the brackets on the right mean
the ordinary free module. For $R=\Z$ this gives the free condensed
abelian group $\Z[\mathcal T]$. In particular, for a light profinite
set $S$, the adjunction and Yoneda's lemma give
$\operatorname{Hom}_R(R[S],M)\cong M(S)$.
This is the ordinary free--forgetful adjunction.

We write $R^{\mathrm{cond}}$ for $R$ when displaying it as the base
of a condensed derived category. Let $\D(R^{\mathrm{cond}})$ be the
unbounded derived dg category of $\operatorname{Mod}_{\mathrm{cond}}(R)$.
We use cohomological grading: $X[1]^n=X^{n+1}$. We write
$\D^{\leq0}(R^{\mathrm{cond}})$ for the full subcategory of connective objects,
namely those with vanishing cohomology in positive degrees.
Tensor products and $\RHom$ are derived
unless an ordinary model is explicitly given. Here $\RHom$ denotes
\emph{internal} derived Hom, with values in condensed modules, rather
than the complex of global morphisms.

The category $\operatorname{Mod}_{\mathrm{cond}}(R)$ is Grothendieck abelian;
in particular, filtered colimits and coproducts are exact.
These properties do not make arbitrary free modules on light profinite sets
projective. The special internal projectivity statement below is the
property needed in this paper.

\subsection{Free condensed modules}

\begin{lemma}\label{lem:free-compact-abelian}
For every light profinite set $S$, the free condensed module $R[S]$
is compact in the abelian category $\operatorname{Mod}_{\mathrm{cond}}(R)$:
the functor $\operatorname{Hom}_R(R[S],-)$ preserves filtered colimits.
\end{lemma}
\begin{proof}
Since covering families are finite, the sheaf condition is expressed
using finite products and equalizers. Filtered colimits commute with
these finite limits in sets, so filtered colimits of condensed
$R$-modules are computed on each light profinite test space.
For a filtered diagram $(M_\alpha)_\alpha$, the free--forgetful
adjunction and Yoneda's lemma therefore give
\[
 \begin{aligned}
 \operatorname{Hom}_R(R[S],\colim_\alpha M_\alpha)
 &\cong (\colim_\alpha M_\alpha)(S)\\
 &\cong \colim_\alpha M_\alpha(S)
 \cong \colim_\alpha\operatorname{Hom}_R(R[S],M_\alpha).
 \end{aligned}
\]
\end{proof}

For a light profinite set $S=\lim_i S_i$, the underlying condensed set
of the free condensed abelian group $\Z[S]$ admits the following
presentation as a filtered colimit of light profinite sets:
\[
 \Z[S]=\colim_{n\geq0}\lim_i
 \left\{\mu_i\in\Z[S_i]:\sum_{s\in S_i}|\mu_i(s)|\le n\right\}.
\]
At each bound $n$ the inverse limit is light profinite. Equivalently,
it is the compact image of finitely many signed tuples of points of
$S$; the finite-quotient description records collisions and cancellation.
Base change gives $R[S]=R\otimes_{\Z}\Z[S]$. The free-object universal
property supplies
\[
 \Z[S]\otimes_{\Z}\Z[S']\simeq\Z[S\times S'].
\]
Indeed, bilinear maps out of the left side are exactly condensed
maps from $S\times S'$ to the target module. These formulas describe
the free modules and their bounded subsets used in the integral resolution.

Write $\N^*=\N\cup\{\infty\}$ for the one-point compactification of
$\N$, and put
\[
 P=\Z[\N^*]/\Z[\infty].
\]
The inclusion of the point $\infty$ is split by augmentation, so this
quotient is also a direct summand of $\Z[\N^*]$. We use the following
foundational theorem of Clausen--Scholze; a detailed account is
\cite[Theorem 2.3.3]{RC}.

\begin{theorem}\label{thm:internal-P}
In light condensed abelian groups, $P$ is internally projective and
internally compact. Explicitly,
$\underline{\operatorname{Hom}}_{\Z}(P,-)$ is exact and commutes with
filtered colimits. For a light condensed ring $R$, the same properties
hold for $P_R=R\otimes_{\Z}P$ in $\operatorname{Mod}_{\mathrm{cond}}(R)$.
\end{theorem}

The base-change assertion follows from
\[
 \underline{\operatorname{Hom}}_R(R\otimes_{\Z}P,M)
 \simeq\underline{\operatorname{Hom}}_{\Z}(P,M).
\]
Finite tensor powers of $P_R$ are internally projective and internally
compact by iterating this adjunction. Moreover $P_R$ is flat: free
condensed modules are flat, and the reduced module is a direct summand
of a free one. Thus bounded complexes of such tensor powers compute
both the derived tensor and the derived internal Hom used below.

A morphism $P\to M$ is a null sequence in $M$. More precisely, over a
light profinite parameter set $S$, it is a morphism
$S\times\N^*\to M$ which vanishes on $S\times\{\infty\}$. This
parametrized formulation is essential. For a topological module it
means continuity of the whole family, including the limit point;
checking convergence separately at each point of $S$ is insufficient.
The same description applies to the one-point compactification of any
countable discrete set, in particular the set of finite binary words.

\subsection{Analytic structures as complete subcategories}

We use the complete-subcategory formulation of analytic rings
\cite[Section 4.1]{RC}. An uncompleted analytic structure on $R$ is
specified by a full presentable stable subcategory
$\mathcal C\subseteq\D(R^{\mathrm{cond}})$ with the following properties:
\begin{enumerate}
 \item $\mathcal C$ is closed under all limits and colimits computed in
       $\D(R^{\mathrm{cond}})$;
 \item if $Y\in\mathcal C$ and $X\in\D(R^{\mathrm{cond}})$, then
       $\RHom_R(X,Y)\in\mathcal C$;
 \item its inclusion has a left adjoint $L$ which preserves
       $\D^{\leq0}$.
\end{enumerate}
If $R\in\mathcal C$, this is an analytic structure on the unchanged
underlying ring $R$. Its objects are called \emph{complete}, $L$ is
\emph{derived completion}, and its completed free module on $S$ is
$L(R[S])$. Without $R\in\mathcal C$, completing the structure also
completes its underlying ring. We distinguish these cases when
specializing the universal plasmatic construction.

We will use the standard criterion that a completeness condition
which is accessible, detected on cohomology, closed under limits and
colimits and under internal Hom into complete objects defines such a
structure. In particular its reflector preserves $\D^{\leq0}$.
This is a condition on derived internal Hom and derived limits; a
closure assertion about ordinary products alone is not a substitute.
The light projectivity theorem makes these conditions directly
checkable for the operator introduced in Section~3.

Completion is exact as a functor between stable categories and
preserves colimits. For complete $X,Y$, the analytic tensor product is
\[
 X\otimes_{R^{\mathrm{an}}}^{L}Y
   :=L(X\otimes_R^L Y).
\]
Internal-Hom closure makes the kernel of $L$ a tensor ideal: if $LK=0$
and $Y$ is complete, then
$\operatorname{Map}(K\otimes_R X,Y)
 \simeq\operatorname{Map}(K,\RHom_R(X,Y))=0$.
This proves the compatibility of completion with the displayed tensor
product.

A ring homomorphism $R\to R'$ is a morphism of analytic structures
when restriction of scalars takes $R'$-complete modules to
$R$-complete modules. Extension of scalars is then ordinary derived
extension followed by the target completion. Over a fixed underlying
ring, this convention reverses containment of complete subcategories.

\begin{proposition}[Fixed-ring intersections]\label{prop:intersection}
Let $\{\mathcal C_i\}_{i\in I}$ be a small family of analytic complete
subcategories of $\D(R^{\mathrm{cond}})$. Their intersection is the complete category
of the colimit analytic structure on $R$:
\[
 \mathcal C=\bigcap_i\mathcal C_i.
\]
In particular it contains $R$ and its reflector preserves
$\D^{\leq0}$.
\end{proposition}
\begin{proof}
This is the fixed-ring colimit theorem
\cite[Lemma 4.1.10]{RC}. Its universal property can also be seen from
restriction of scalars: a structure receives compatible analytic maps
from all the given structures exactly when its complete modules belong
to every $\mathcal C_i$. Limits, colimits, and internal-Hom closure
are inherited by the intersection. The colimit theorem supplies the
reflector and its connective property.
\end{proof}

\subsection{Solid and gaseous comparison}

The unary difference operator on null sequences is
\[
 (1-q\,\mathrm{shift})(a)_n=a_n-q a_{n+1}.
\]
The solid condition is its invertibility for $q=1$ over $\Z$.
The corresponding universal gaseous condition uses the discrete
coefficient ring $\Z[q]$ and the same unary operator; specializing
$q=1/2$ over $\R$ or $\mathbb C$ gives the gaseous analytic structures.
These are light condensed constructions of Clausen--Scholze
\cite{AS,RC}. Section~\ref{sec:basic-specializations} identifies them
with the one-branch specializations of the plasmatic construction.
In contrast, the measure modules of Section~5 are defined directly as
light condensed modules. Their definition does not presuppose a
liquid category in this setting.

\section{Plasmatic analytic rings}\label{sec:plasmatic}

\subsection{The universal construction}\label{sec:universal-plasmatic}

Let $\mathscr{W}=\coprod_{n\geq0}\{0,1\}^n$ be the set of finite binary words,
including the empty word $\varnothing$, and let $\mathscr{W}^*=\mathscr{W}\cup\{\infty\}$
be its one-point compactification. Write
\[
 P_{\mathscr{W}}=\Z[\mathscr{W}^*]/\Z[\infty].
\]
An enumeration of $\mathscr{W}$ identifies $P_{\mathscr{W}}$ with the object $P$ of
Section~\ref{sec:background}; no construction below depends on an
enumeration. The maps $w\mapsto wi$ for $i=0,1$ extend continuously
to $\mathscr{W}^*$ by fixing $\infty$. Put $A=\Z[q_0,q_1]$, with the discrete
condensed structure, and $P_A=A\otimes_\Z P_{\mathscr{W}}$. Define
\begin{equation}\label{eq:plasmatic-tau}
 \tau:P_A\longrightarrow P_A,
 \qquad e_w\longmapsto e_w-q_0e_{w0}-q_1e_{w1}.
\end{equation}
Here $e_w$ denotes the generator corresponding to $w$.

More generally, for a commutative light condensed ring $R$ and
$f_0,f_1\in R(*)$, put $P_R=R\otimes_\Z P_{\mathscr{W}}$ and
\[
 \tau_f(e_w)=e_w-f_0e_{w0}-f_1e_{w1},\qquad
 B_f=\cofib(\tau_f).
\]
The cofiber is taken in $\D(R^{\mathrm{cond}})$. The root defines a canonical map
$\eta_f:R\to B_f$, by composing $1\mapsto e_{\varnothing}$ with the
cofiber map. This specifies the map used in the completion constructions.

\begin{definition}\label{def:plasmatic-module}
An object $M\in\D(R^{\mathrm{cond}})$ is \emph{$(f_0,f_1)$-plasmatic} if
\[
 \tau_f^*:\RHom_R(P_R,M)\longrightarrow\RHom_R(P_R,M)
\]
is an equivalence. Equivalently, $\RHom_R(B_f,M)=0$.
We write $\D(R^{\pl{f_0}{f_1}})$ for this full subcategory.
\end{definition}

For a module in degree zero, $\underline{\operatorname{Hom}}_R(P_R,M)$
is the module of null families $(a_w)_{w\in\mathscr{W}}$, and the operator in
the definition is
\begin{equation}\label{eq:tree-difference}
 (1-T_f)a=(a_w-f_0a_{w0}-f_1a_{w1})_{w\in\mathscr{W}}.
\end{equation}
A null family means a morphism $\mathscr{W}^*\to M$ taking $\infty$ to zero;
this interpretation also applies to families parametrized by a light
profinite set. For a general condensed module it is a morphism, rather
than merely a condition on a sequence of elements of $M(*)$.

\begin{proposition}\label{prop:plasmatic-existence}
The completeness condition of Definition~\ref{def:plasmatic-module}
defines an uncompleted analytic structure on $R$. It is an analytic
structure on the same underlying ring whenever $R$ is
$(f_0,f_1)$-plasmatic. In particular,
\[
 \Z[q_0,q_1]^{\pl{q_0}{q_1}}
\]
is an analytic ring.
\end{proposition}

\begin{proof}
The object $P_R$ is internally compact and internally projective:
these properties follow from those of $P_{\mathscr{W}}$ by the base-change
adjunction. Consequently the functor
$H=\underline{\operatorname{Hom}}_R(P_R,-)$ is exact and preserves
filtered colimits. It also preserves limits, and hence finite direct
sums. It therefore preserves arbitrary direct sums and all colimits
in the abelian category of condensed $R$-modules.

The full subcategory on which the natural transformation
$\tau_f^*:H\to H$ is invertible is thus closed under limits,
colimits, kernels, cokernels, and extensions. Its derived analogue is
closed under all limits and colimits, since derived $H$ is exact and
preserves sums. Moreover internal projectivity gives
\[
 H^k\RHom_R(P_R,M)
 =\underline{\operatorname{Hom}}_R(P_R,H^kM),
\]
so completeness is detected on cohomology. Finally, if $M$ is complete
and $C\in\D(R^{\mathrm{cond}})$, the equivalence
\[
 \RHom_R(P_R,\RHom_R(C,M))
 \simeq\RHom_R(C,\RHom_R(P_R,M))
\]
shows that $\RHom_R(C,M)$ is complete. The complete-subcategory
criterion of Section~\ref{sec:background} now applies. Presentability
also follows by expressing completeness as orthogonality to the set
of objects $B_f\otimes_\Z\Z[S]$, for light profinite $S$.
The inherited t-structure makes the inclusion t-exact; its left
adjoint consequently preserves connective objects, as required.

For discrete $R$, a null family in $R$, including a family over a
compact parameter space, is uniformly zero outside a finite subset of
$\mathscr{W}$. The tree shift $T_f$ is locally nilpotent on such families, and
$\sum_{n\geq0}T_f^n$ is the inverse of $1-T_f$. Thus every discrete
$R$ is complete for this condition, in particular $A=\Z[q_0,q_1]$.
\end{proof}

This argument uses the exactness and internal compactness of $P$,
rather than an algebra structure on the binary-tree cofiber $B_f$.
The foundational properties of $P$ and of analytic structures used here
are recalled in Section~\ref{sec:background}; see also
\cite[Theorem 2.3.3 and Section 4.1]{RC}.

\subsection{Specialization}\label{sec:plasmatic-specialization}

The ring map
\[
 A\longrightarrow R,\qquad q_i\longmapsto f_i,
\]
base-changes \eqref{eq:plasmatic-tau} to $\tau_f$. Hence the induced
analytic completeness condition is precisely
Definition~\ref{def:plasmatic-module}. Its universal property is the
following: for an analytic ring $\mathcal C$ equipped with a ring map
$R\to\mathcal C^{\triangleright}$, this map is a morphism from the
induced plasmatic structure if and only if restriction of scalars
sends every $\mathcal C$-complete module to an $(f_0,f_1)$-plasmatic
$R$-module.

If $R$ is not itself complete, the induced structure is initially
uncompleted. Its analytic completion replaces the underlying ring by
its derived completion. We therefore use the notation
$R^{\pl{f_0}{f_1}}$ for an analytic ring with unchanged underlying
$R$ only after checking completeness of $R$; the complete subcategory
is defined without this extra hypothesis. Likewise, change of scalars
and completed tensor products have the meaning fixed in Section~2.

\subsection{Stability under multiplication}\label{sec:plasmatic-stability}

We first describe the summation operation implicit in completeness.
If $M$ is $(f_0,f_1)$-plasmatic, set
\[
 \Sigma_f=\operatorname{ev}_{\varnothing}(1-T_f)^{-1}:
 \RHom_R(P_R,M)\longrightarrow M.
\]
All the following constructions are morphisms of condensed modules.
Their descriptions by arrays indicate the continuous maps of the test
spaces that induce them; they also describe the corresponding maps on
derived internal Hom.

\begin{lemma}\label{lem:tree-kernels}
The maps of pointed sets given on finite words by
\[
 (w,u)\longmapsto wu,
 \qquad
 (w,u,v)\longmapsto
 \begin{cases}wu,&u=v,\\ \infty,&u\ne v,\end{cases}
\]
extend continuously from $(\mathscr{W}^*)^2$ and $(\mathscr{W}^*)^3$ to $\mathscr{W}^*$,
respectively, by taking any tuple containing $\infty$ to $\infty$.
\end{lemma}

\begin{proof}
Every finite word has finitely many decompositions as a concatenation.
For the second map a finite fiber consists of finitely many triples
$(w,u,u)$. Thus the inverse image of a finite subset is finite and
closed. Each finite fiber is also open, since finite words are isolated
in $\mathscr{W}^*$. These are exactly the continuity conditions for the
one-point compactification.
\end{proof}

\begin{proposition}\label{prop:plasmatic-product}
If $M\in\D(R^{\mathrm{cond}})$ is both $(f_0,f_1)$-plasmatic and
$(g_0,g_1)$-plasmatic, then it is
$(f_0g_0,f_1g_1)$-plasmatic.
\end{proposition}

\begin{proof}
Lemma~\ref{lem:tree-kernels} defines the jointly null array
\[
 Da(w,u,v)=\mathbf1_{u=v}a_{wu}.
\]
By the internal-Hom closure proved above, the operations $\Sigma_f$
in $u$ and $\Sigma_g$ in $v$ are available and commute. Define
\begin{equation}\label{eq:diagonal-tree-sum}
 (Ka)_w=\Sigma_f^{\,u}\Sigma_g^{\,v}
          \bigl(\mathbf1_{u=v}a_{wu}\bigr).
\end{equation}
The remaining variable $w$ is still a null variable: the displayed
construction is a map from $\RHom_R(P_R,M)$ to itself.

Here are both inverse identities. Let $X$ and $Y$ be the tree shifts
with coefficients $f$ and $g$ in variables $u$ and $v$. Then
\[
 (1-XY)D=D(1-T_{fg}),\qquad
 1-XY=(1-X)+X(1-Y).
\]
Applying the two summations, the first term on the right evaluates
$u=\varnothing$ and leaves only $v=\varnothing$; the second evaluates
$v=\varnothing$ after shifting $u$ and is zero. Thus
$K(1-T_{fg})=1$.

For the other identity use the root recursion for summation,
\[
 \Sigma_f(b)=b_{\varnothing}
     +\sum_{i=0}^1f_i\Sigma_f(b_{iu}).
\]
It follows from the defining inverse identity for $1-T_f$, since
prefixing by $i$ commutes with the shifts that append a letter.
Applying this recursion in both variables to the diagonal array gives
\[
 (Ka)_w=a_w+\sum_{i=0}^1 f_ig_i(Ka)_{wi}.
\]
Therefore $(1-T_{fg})K=1$. The identities used are identities of the
continuous kernels of Lemma~\ref{lem:tree-kernels} and of scalar
actions. In particular, this argument does not reduce equality of
condensed morphisms to equality on $M(*)$. The same identities apply
to derived internal Hom.
\end{proof}

\begin{proposition}\label{prop:nilpotent-rescaling}
Suppose that $g_0,g_1\in R(*)$ are topologically nilpotent, in the
sense that $n\mapsto g_i^n$ extends to a morphism $\N^*\to R$ taking
$\infty$ to zero. If $M$ is $(f_0,f_1)$-plasmatic, then it is
$(f_0g_0,f_1g_1)$-plasmatic.
\end{proposition}

\begin{proof}
For $u=i_1\cdots i_n$ put $g_u=g_{i_1}\cdots g_{i_n}$ and
$g_{\varnothing}=1$. These products define a null family on $\mathscr{W}$.
Indeed, multiply the two null families of powers on
$\N^*\times\N^*$ and collapse its boundary to a point. The resulting
pointed compact space is the one-point compactification of $\N^2$.
The map from $\mathscr{W}$ to $\N^2$ counting the zeros and ones has finite
fibers and is proper, so the required family follows by pullback.
This also proves the assertion intrinsically for condensed $R$.

Concatenation and the scalar action now give a jointly null array
\[
 C_ga(w,u)=g_u a_{wu}.
\]
Set $(Ka)_w=\Sigma_f^{\,u}(g_u a_{wu})$. Since
\[
 (1-T_f^{\,u})C_g=C_g(1-T_{fg}),
\]
summation followed by root evaluation gives $K(1-T_{fg})=1$.
The root recursion, together with $g_{iu}=g_ig_u$, gives
$(Ka)_w=a_w+\sum_i f_ig_i(Ka)_{wi}$, proving the opposite identity.
Every operation has been constructed using continuous pointed maps
and the module action, so again the proof applies in $\D(R^{\mathrm{cond}})$.
\end{proof}

\subsection{One-parameter and real specializations}
\label{sec:basic-specializations}

\begin{proposition}\label{prop:unary-specialization}
For $q\in R(*)$, the $(q,0)$-plasmatic condition is equivalent to
the one-parameter condition that $1-q\,\mathrm{shift}$ act
invertibly on $\RHom_R(R\otimes_\Z P,M)$.
\end{proposition}

\begin{proof}
Every word is uniquely $r0^n$, where $n\geq0$ and $r$ is either
empty or ends in $1$. Let $J$ be the set of these $r$. Thus
$\mathscr{W}\cong J\times\N$, and appending $0$ increments the second
coordinate. There is a canonical homeomorphism
\[
 (J^*\times\N^*)/
 \bigl((J^*\times\{\infty\})\cup
       (\{\infty\}\times\N^*)\bigr)
 \cong (J\times\N)^*.
\]
Indeed, a closed subset of the product disjoint from the boundary is
a compact subset of the discrete set $J\times\N$, hence finite.
Applying reduced free modules gives
$P_{\mathscr{W}}\cong P_J\otimes_\Z P$, under which $\tau_{(q,0)}$
is $1\otimes(1-q\,\mathrm{shift})$.
The unary condition therefore implies the binary condition by the
closed tensor--Hom adjunction. Conversely the chain
$\{0^n:n\geq0\}$ defines a retract of $P_{\mathscr{W}}$ compatible with the
operators, by collapsing all other words to $\infty$. Hence the
binary condition implies the unary condition.
\end{proof}

In particular the specialization $(q_0,q_1)=(1,0)$ over $\Z$
recovers solid modules, and $(q_0,q_1)=(1/2,0)$ over $\R$ or $\mathbb C$
recovers the gaseous structures recalled in Section~2.

\begin{proposition}\label{prop:real-plasmatic-complete}
For $0<c<1/2$, every real Banach space is $(c,c)$-plasmatic.
In particular $\R^{\pl{c}{c}}$ is an analytic ring with underlying
condensed ring $\R$.
\end{proposition}

\begin{proof}
For a Banach space $E$, the internal Hom from $P_{\mathscr{W}}$ is represented
by $c_0(\mathscr{W},E)$, with its supremum norm. A parametrized null family
has uniformly small tails, which identifies continuous maps into
this Banach space with the relevant maps into internal Hom.
The operator $T_c(a)_w=c(a_{w0}+a_{w1})$ has norm at most $2c<1$.
The norm-convergent Neumann series $\sum_{n\geq0}T_c^n$ supplies
the inverse of $1-T_c$. This is a bounded linear map and hence a
condensed morphism. Internal projectivity of $P_{\mathscr{W}}$ identifies this
calculation with the derived one.
\end{proof}

\begin{corollary}\label{cor:parameter-transition}
If $0<c_1<c_2<1/2$, then
\[
 \D(\R^{\pl{c_2}{c_2}})
 \subseteq\D(\R^{\pl{c_1}{c_1}}).
\]
The identity on $\R$ consequently defines an analytic morphism
$\R^{\pl{c_1}{c_1}}\to\R^{\pl{c_2}{c_2}}$.
\end{corollary}

\begin{proof}
Apply Proposition~\ref{prop:nilpotent-rescaling} with
$g_0=g_1=c_1/c_2$, whose powers tend to zero. The direction of the
analytic morphism follows from the restriction-of-scalars definition.
\end{proof}

\subsection{The intersection analytic structure}\label{sec:intersection}

Fix $0<c<1/2$. The preceding analytic morphisms make
$\{\R^{\pl{c'}{c'}}:0<c'<c\}$ a filtered family on a fixed underlying
ring. Its analytic colimit, denoted $\R^{<c}$, has
\begin{equation}\label{eq:intersection-category}
 \D(\R^{<c})
 =\bigcap_{0<c'<c}\D(\R^{\pl{c'}{c'}}).
\end{equation}
This is the fixed-ring colimit principle of Section~2. Since $\R$
belongs to every constituent complete category, it is already an
analytic structure on $\R$. Its derived completion is denoted
$L_{<c}$. The family can equivalently be indexed by any increasing
sequence $c_n\uparrow c$, by Corollary~\ref{cor:parameter-transition}.
Thus the existence of this structure is independent of the measure
calculation in Section~5.

\section{Completion and homotopy lifting}\label{sec4:completion}

There are two ways to approach a completion problem. One can construct
the reflection $LX$ of an object $X$, or one can prove that a given map
$f:M\to N$ becomes an equivalence under $L$. In the second problem it
suffices to kill the cofiber of $f$. We give a criterion for doing this
on a resolution. In Section~\ref{sec5c:lifting} the required maps will
come from reading prefixes of binary sequences.

\subsection{Completion associated with an adjunction}\label{sec4:evaluation}

Let $G:\mathcal E\rightleftarrows\mathcal C:H$ be an adjunction of
presentable stable $\infty$-categories, with $G$ left adjoint to $H$.
Both functors are exact by stability. Assume that $H$ preserves
sequential colimits. Call $Y\in\mathcal C$
\emph{complete} if $H(Y)=0$. Define $V$ by the cofiber sequence
\[
 GH(X)\xrightarrow{\mathrm{ev}_X}X\xrightarrow{v_X}V(X),
\]
where $\mathrm{ev}$ is the counit.

\begin{theorem}[Completion by evaluation]\label{thm4:evaluation}
Set $X_0=X$ and $X_{n+1}=V(X_n)$, with transition $v_{X_n}$.
The map from $X_0$ exhibits
\begin{equation}\label{eq4:canonical-telescope}
 LX\simeq\colim_{n\ge0}X_n
\end{equation}
as the reflection into $\ker H$. The kernel of $L$ is the localizing
subcategory generated by the image of $G$.
\end{theorem}
\begin{proof}
The adjunction unit at $H(X)$ splits $H(\mathrm{ev}_X)$ by the
triangle identities. Hence $H(v_X)$ is nullhomotopic. The telescope
triangle shows that a sequence of null maps has zero colimit, so
$H(\colim_n X_n)\simeq\colim_n H(X_n)=0$.

For complete $Y$ the space
$\operatorname{Map}(GH(X_n),Y)\simeq\operatorname{Map}(H(X_n),H(Y))$
is contractible. Thus each transition induces an equivalence on
mapping spaces into $Y$. Taking their limit proves the universal
property. The same adjunction shows that $L$ kills every $G(Z)$.
Conversely, each successive cofiber is $GH(X_n)[1]$, so the cofiber
of $X\to LX$ lies in the localizing subcategory generated by the image
of $G$. This proves the kernel assertion.
\end{proof}

For a commutative light condensed ring $R$, put
$\mathcal D=\D(R^{\mathrm{cond}})$ and write $[A,X]=\RHom_R(A,X)$.
All tensor products in $\mathcal D$ are derived over $R$.
An object $B$ is \emph{internally compact} if $[B,-]$ preserves
filtered colimits. Applying the theorem to $B\otimes -\dashv[B,-]$
gives a reflector $L_B$ onto
\[
 B^\perp=\{Y:[B,Y]=0\}.
\]
Its kernel is the localizing tensor ideal generated by $B$.
For a small family $(B_\alpha)$ of internally compact objects take
$H(X)=([B_\alpha,X])_\alpha$ with values in $\prod_\alpha\mathcal D$.
The same construction computes reflection into
$\bigcap_\alpha B_\alpha^\perp$ using the single evaluation map
\[
 \bigoplus_\alpha B_\alpha\otimes[B_\alpha,X]\longrightarrow X.
\]
In particular this applies to \eqref{eq:intersection-category}.

\subsection{Homotopy lifting}\label{sec4:construction}

Let $L$ now be any exact reflective localization of a stable
$\infty$-category $\mathcal C$, with unit $\ell_X:X\to LX$.
We regard $L$ as an endofunctor and call its local objects complete.
Let $u:\mathrm{id}\to F$ be a natural transformation such that $u_Y$
is an equivalence for every complete $Y$. The objects $F(X)$ need
not themselves be complete.

\begin{lemma}[Detection of zero maps]\label{lem4:nullunit}
If $a:Z\to X$ satisfies $u_Xa\simeq0$, then $L(a)=0$.
\end{lemma}
\begin{proof}
Naturality gives $u_{LX}\ell_Xa=F(\ell_X)u_Xa=0$. Since $u_{LX}$
is invertible, $\ell_Xa=0$. Its adjoint is $L(a)$.
\end{proof}

\begin{corollary}[Homotopy lifting]\label{lem4:homotopy-lift}
Let $f:M\to N$ and $Q=\cofib(f)$. If $u_Q$ is nullhomotopic, then
$L(f)$ is an equivalence. For exact $F$, a nullhomotopy of $u_Q$
amounts to a diagonal lift in the naturality square
\[
 \begin{tikzcd}[row sep=large,column sep=large]
 M \arrow[r,"f"] \arrow[d,"u_M"']
   & N \arrow[d,"u_N"] \arrow[dl,"h" description] \\
 F(M) \arrow[r,"F(f)"'] & F(N)
 \end{tikzcd}
\]
with homotopies $hf\simeq u_M$ and $F(f)h\simeq u_N$ whose pasting
agrees coherently with the specified homotopy of the square.
\end{corollary}
\begin{proof}
Apply Lemma~\ref{lem4:nullunit} to $\operatorname{id}_Q$ to obtain
$LQ=0$. Exactness of $L$ gives the claim. For the description of
the lift, identify $F(M)$ with the fiber of $F(N)\to F(Q)$.
A lift of $u_N$ is a nullhomotopy of $N\to F(N)\to F(Q)$.
The square prescribes such a nullhomotopy on $M$ via $u_M$.
Extending it over $N$ is precisely a nullhomotopy of the induced
map $Q\to F(Q)$, by the universal property of the cofiber.
\end{proof}

\begin{corollary}[Finite truncations]\label{prop4:resolutioncriterion}
Suppose $\mathcal C=\mathcal D$ and complete objects are closed under
sequential colimits. Let $Z^\bullet\to Q$ be a resolution in degrees
at most zero, and let $a_d:Z^{\ge-d}\to Q$ be the augmentation on the
brutal truncation in degrees $-d,\ldots,0$. If for every $d$ there
is a transformation $u_d:\mathrm{id}\to F_d$ as above such that
$(u_d)_Q a_d\simeq0$, then $LQ=0$.
\end{corollary}
\begin{proof}
We have $LQ\simeq\colim_d L(Z^{\ge-d})$ in $\mathcal D$, and
Lemma~\ref{lem4:nullunit} makes each structure map $L(a_d)$ zero.
Cohomology commutes with filtered colimits in $\mathcal D$, so each
cohomology module of $LQ$ vanishes. No compatibility between the
chosen nullhomotopies for different $d$ is needed.
\end{proof}

\subsection{Factorization through an augmented resolution}\label{sec4:factorization}

A lift on a whole resolution can often be written as a chain map.
To see this, let $c:K\to\mathrm{id}$ be a natural augmentation on
$\mathcal C$ such that $K(Y)=0$ for every complete $Y$.

\begin{proposition}[Factorization criterion]\label{prop4:factorization}
If $a:Z\to X$ factors through $c_X:K(X)\to X$, then $L(a)=0$.
In particular, if a resolution $Z^\bullet\xrightarrow{\sim}X$ factors
through $c_X$, then $LX=0$.
\end{proposition}
\begin{proof}
The map $\ell_Xc_X=c_{LX}K(\ell_X)$ factors through $K(LX)=0$.
Thus $\ell_Xa=0$, which gives $L(a)=0$ by adjunction. In the second
case inverting the resolution gives a section of $c_X$.
\end{proof}

This is Lemma~\ref{lem4:nullunit} with $F(X)=\cofib(c_X)$.
The fiber sequence $K(X)\to X\to F(X)$ identifies a factorization
of $a$ through $K(X)$ with a nullhomotopy of $Z\to X\to F(X)$.

Here is a general source of such augmentations. Suppose $\mathcal C$
admits geometric realizations of semisimplicial objects. Given
$e:T\to\mathrm{id}$ with $T(Y)=0$ on complete objects, form the
augmented semisimplicial diagram with $T^n(X)$ in degree $n-1$ for
$n\ge1$. Its $i$-th face applies $e$ in slot $i$,
\[
 e_i=T^{i-1}eT^{n-i}:T^n(X)\longrightarrow T^{n-1}(X),
 \qquad 1\le i\le n.
\]
Composition of endofunctors supplies the face coherences.
The realization $K(X)$ of the positive powers is augmented to $X$
by $e$. It vanishes on complete objects since every term does.
Thus a map of augmented semisimplicial objects from a resolution of
$X$ to this diagram over $X$ suffices to prove $LX=0$.

\subsection{Pointed objects and the resolution lifting criterion}\label{sec4:faces}

Return to $\mathcal D$ and an internally compact $B$. A point
$\eta:R\to B$ gives the augmentation
\[
 T(X)=[B,X]\xrightarrow{\eta^*}X.
\]
By tensor--Hom adjunction the term in degree $n-1$ is
$T^n(X)\simeq[B^{\otimes n},X]$. Ordering the slots from the outermost
Hom to the innermost, $e_i$ evaluates at $\eta$ in slot $i$.
Write $K_\eta(X)$ for the realization of this diagram.
We describe the resulting test when $B$ has a two-term presentation
\[
 B=[P_1\xrightarrow{\tau}P_0]\quad\text{in degrees }-1,0,
 \qquad b=\eta(1)\in P_0(*),
\]
where the $P_i$ are flat and internally projective and the point is
represented by the indicated chain map. For a module $Q$ in degree
zero, put
\[
 A_n(Q)=\underline{\operatorname{Hom}}_R(P_0^{\otimes n},Q),
 \qquad A_0(Q)=Q.
\]
On $A_n(Q)$ let $D_i$ be precomposition with $\tau$ in slot $i$,
so that the source of the resulting multilinear map has $P_1$ in
that slot. Write $e_i:A_n(Q)\to A_{n-1}(Q)$ for evaluation at $b$.

\begin{theorem}[Resolution lifting criterion]\label{thm4:faces}
Let $Z^\bullet\to Q$ be an exact augmented resolution
\[
 \cdots\longrightarrow Z^{-2}\longrightarrow Z^{-1}
 \longrightarrow Z^0\xrightarrow{\epsilon}Q\longrightarrow0
\]
with differential $\partial:Z^{-p}\to Z^{1-p}$ given for $p\ge1$
by $\sum_{i=1}^{p+1}(-1)^{i-1}d_i$. Suppose there are $R$-linear maps
$w_p:Z^{-p}\to A_{p+1}(Q)$ for $p\ge0$ satisfying
\begin{equation}\label{eq4:faces}
 D_iw_p=0\quad(p\ge0),\qquad
 e_iw_p=w_{p-1}d_i\quad(p\ge1),\qquad e_1w_0=\epsilon
\end{equation}
for all applicable slots. Then $L_BQ=0$.
\end{theorem}
\begin{proof}
For a complex $X$ use the rows
$C_n(X)=\underline{\operatorname{Hom}}_R(B^{\otimes n},X)$ for
$n\ge1$. These compute derived internal Hom by flatness, internal
projectivity and tensor--Hom adjunction. Place row $n$ in horizontal
degree $1-n$ and take the direct-sum total complex with differential
\[
 d\big|_{C_n}=(-1)^{n-1}d_{\mathrm{int}}
             +\sum_{i=1}^{n}(-1)^{i-1}e_i,
\]
omitting the sum for $n=1$. Evaluation at $b$ on row one gives the
augmentation to $X$, zero on higher rows. The face identities and
commutation with the internal differential give $d^2=0$.

This is the alternating face model of $K_\eta(X)$. Indeed, the chains
of the standard simplices resolve the constant diagram on nonempty
finite ordinals and increasing injections. In degree $p$ these chains
are freely generated by injections from the ordinal with $p+1$
elements. Tensoring this resolution over the indexing category with
the semisimplicial diagram gives the displayed total complex.
One can also check its two required properties directly. Filtering by
the first $k$ rows gives successive quotients $C_k(X)[k-1]$.
By exactness of filtered colimits the total complex preserves
quasi-isomorphisms and vanishes in $\mathcal D$ for complete $X$,
since then $[B^{\otimes k},X]=0$ for every $k\ge1$.

For $X=Q$, the internal degree-zero term of $C_{p+1}(Q)$ is
$A_{p+1}(Q)$. The equations $D_iw_p=0$ say exactly that $w_p$ takes
values in its cycles. The remaining identities in \eqref{eq4:faces}
give a chain map $Z^\bullet\to K_\eta(Q)$ over $\epsilon$.
Proposition~\ref{prop4:factorization} now gives $L_BQ=0$.
\end{proof}

In particular, for an inclusion $M\hookrightarrow N$ one may work
entirely in $Q=N/M$. Representatives for $w_p$ in $N$ need only be
linear and satisfy \eqref{eq4:faces} modulo $M$. If representatives
exist on covers, their classes must agree on overlaps. These checks
are made on parametrized families of sections.

\subsection{Tensor nilpotence and the pointed completion formula}\label{sec4:pointed}

The comparison criterion uses any point $\eta:R\to B$. We now ask
when the point also gives a formula for the completion itself.
For an internally compact $B$ put
\[
 I=\fib(\eta),\qquad i:I\longrightarrow R,\qquad U(X)=[I,X].
\]
The fiber sequence
\begin{equation}\label{eq4:pointed}
 [B,X]\xrightarrow{\eta^*}X\xrightarrow{u_X}U(X)
\end{equation}
shows that $u_Y$ is an equivalence for complete $Y$. This also holds
for the iterated unit $Y\to U^n(Y)$.

\begin{theorem}[Pointed completion formula]\label{thm4:pointed}
The following conditions are equivalent.
\begin{enumerate}
\item For every $X$, the map from the zeroth term is a completion map
\begin{equation}\label{eq4:telescope}
 X\longrightarrow\colim_{n\ge0}[I^{\otimes n},X]\simeq L_BX.
\end{equation}
Here $I^{\otimes0}=R$ and the transitions are precomposition with
$i\otimes1:I^{\otimes(n+1)}\to I^{\otimes n}$.
\item For some $m\ge1$ the following map is nullhomotopic.
\begin{equation}\label{eq4:power}
 i^{\otimes m}\otimes1_B:I^{\otimes m}\otimes B\longrightarrow B
\end{equation}
\end{enumerate}
\end{theorem}
\begin{proof}
Assume \eqref{eq4:power} is nullhomotopic. Under tensor--Hom
adjunction, both
\[
 [B,X]\longrightarrow[B,U^m(X)]
 \qquad\text{and}\qquad
 [B,X]\longrightarrow U^m([B,X])
\]
are precomposition with \eqref{eq4:power}, up to symmetry.
The first vanishing shows that after applying $[B,-]$ to the
sequence in \eqref{eq4:telescope}, every composite of $m$ transitions
is zero. Passing to the subsequence of multiples of $m$ and using
internal compactness shows that the colimit is complete.
The second vanishing and Lemma~\ref{lem4:nullunit} applied to the
identity of $[B,X]$ give $L_B[B,X]=0$. Thus \eqref{eq4:pointed}
makes every transition an equivalence after completion. This proves
\eqref{eq4:telescope} with its specified unit.

Conversely, apply \eqref{eq4:telescope} to $X=B$. Its colimit is
zero by Theorem~\ref{thm4:evaluation}. The functor
$\pi_0\operatorname{Map}(B,-)=H^0([B,-])(*)$ commutes with filtered
colimits. Indeed, $B$ is internally compact, filtered colimits are
exact, and evaluation at the point preserves filtered colimits and
is exact because covers of the point split. Thus the identity of $B$
maps to zero at some finite stage $[I^{\otimes m},B]$ with $m\ge1$.
The adjoint of this map is \eqref{eq4:power}.
\end{proof}

\begin{remark}[Comparison with Rodríguez Camargo]
In the internally compact case, Rodríguez Camargo's pointed
construction \cite[Proposition~4.6.2(2)]{RC} uses a pairing
$\mu:B\otimes B\to B$ for which $\mu(\eta\otimes1_B)=1_B$.
Applying $-\otimes B$ to $I\to R\xrightarrow{\eta}B$ shows that
$(\eta\otimes1_B)(i\otimes1_B)=0$. Composing with $\mu$ gives
$i\otimes1_B=0$, so Theorem~\ref{thm4:pointed} recovers his telescope
with $m=1$. The tensor nilpotence criterion requires only the
vanishing of $i^{\otimes m}\otimes1_B$ for some finite $m$.
For the tree operators, Proposition~\ref{prop4:nilpotence} proves
this vanishing with $m=2$ using multiplication on $P$.
\end{remark}

For example, take $B=\cofib(t:R\to R)$ for $t\in R(*)$ with its
cofiber map as point. Then $I=R$ and $i=t$. Multiplication by $t$
on the two-term complex $B$ is nullhomotopic via the identity from
degree zero to degree $-1$. Thus $m=1$ works and
\eqref{eq4:telescope} gives $L_BX\simeq X[t^{-1}]$.

\subsection{Tree operators and solidification}\label{sec4:supplementary}

For tree operators the point at the root satisfies
\eqref{eq4:power} with $m=2$. The proof uses only the algebra of
concatenation and reversal.

\begin{proposition}\label{prop4:nilpotence}
Let $P$ be an associative unital $R$-algebra, internally compact
as a derived $R$-module, with an $R$-linear anti-involution
$z\mapsto\bar z$ fixing $\theta\in P(*)$. Form the triangle
\[
 P\xrightarrow{\tau}P\xrightarrow{j}B
       \xrightarrow{\partial}P[1],\qquad \tau(z)=z\theta .
\]
Point $B$ by $\eta=je$, where $e:R\to P$ is the unit. Then
\begin{equation}\label{eq4:nilpotence}
 I^{\otimes2}\otimes B\xrightarrow{i\otimes i\otimes1}B
\end{equation}
is nullhomotopic.
\end{proposition}
\begin{proof}
Work in the homotopy category. Since $jei=0$, exactness supplies
$v:I\to P$ with $ei=v\theta$. The anti-involution gives
$ei=\theta\bar v$. Writing
$m_v:I\otimes P\to P$ for right multiplication by $v$ after
interchanging the factors, these identities give
\[
 i\otimes1_P=\tau m_v=m_{\bar v}(1_I\otimes\tau).
\]
Put $h=i\otimes1_B$. The first factorization gives
$h(1_I\otimes j)=0$ since $j\tau=0$. The second gives
\[
 \partial h=(i\otimes1_{P[1]})(1_I\otimes\partial)=0
\]
since $\tau[1]\partial=0$. Hence $h=jk$ for some $k:I\otimes B\to P$.
It follows that
$h(1_I\otimes h)=h(1_I\otimes j)(1_I\otimes k)=0$.
This composite is \eqref{eq4:nilpotence}.
The object $B$ is internally compact as a cofiber, so
Theorem~\ref{thm4:pointed} applies.
\end{proof}

For the binary tree, $P=P_R$ is the reduced free module on the
compactified word set. Concatenation, with $\infty$ absorbing, is
continuous since each finite word has finitely many decompositions.
It makes $P$ an algebra with unit $e_{\varnothing}$. Word reversal
is an anti-involution fixing $\theta=1-f_0e_0-f_1e_1$.
Thus Proposition~\ref{prop4:nilpotence} applies to the root point
of Section~\ref{sec:universal-plasmatic}. The same proof applies
to the unary tree, with concatenation given by addition of indices.

\begin{remark}[Solidification of the real numbers]\label{rem4:solid-real}
Here is a finite calculation using only Lemma~\ref{lem4:nullunit}.
For solidification over $\Z$, take $P=\Z[\N^*]/\Z[\infty]$,
$\tau(e_n)=e_n-e_{n+1}$ and $b=e_0$. Use the fiber model
\[
 I=[\Z\oplus P\xrightarrow{d_I}P],\qquad
 d_I(a,u)=ae_0-\tau(u),\qquad i(a,u)=a
\]
in degrees zero and one. Then $I^0$ has
generators $g_0=(1,0)$ and $g_{m+1}=(0,e_m)$, with
$d_I g_m=e_m-e_{m-1}$ if $e_{-1}=0$.
To nullhomotope $\R\to[I^{\otimes2},\R]$, send $x\in\R$ to the
degree $-1$ cochain with values
\[
 (e_m,g_n)\longmapsto\frac{(m+1)x}{(m+n+1)(m+n+2)},\qquad
 (g_m,e_n)\longmapsto\frac{(n+1)x}{(m+n+1)(m+n+2)}.
\]
These families tend jointly to zero as $m+n\to\infty$, uniformly
for $x$ in compact sets. Their differential at $(g_m,g_n)$ is the
sum of the two values minus the incoming values from $(m-1,n)$
and $(m,n-1)$, with missing terms zero. For $m+n>0$ both sums are
$x/(m+n+1)$. At $(0,0)$ the difference is $x$. This is exactly
precomposition with $i^{\otimes2}$, so Lemma~\ref{lem4:nullunit} for
$F=U^2$ gives $L_B(\R)=0$.
\end{remark}

\section{Completion of free real modules}\label{sec:real-completion}

\subsection{Measure modules}

Let $S=\lim_i S_i$ be a light profinite set, presented by finite
continuous quotients. For $0<r<1$ and $b>0$, put
\begin{equation}\label{eq5:measurestage}
 K_{r,b}(S)=\lim_i
 \left\{\mu_i\in\R[S_i]:
                   \sum_{s\in S_i}|\mu_i(s)|^r\le b\right\}.
\end{equation}
The transition maps are pushforwards. They preserve the displayed
bound because $|x+y|^r\le|x|^r+|y|^r$. The finite-dimensional stages
are compact Hausdorff; their countable inverse limit is compact
metrizable. We equip it with this topology, and define light condensed
modules
\begin{equation}\label{eq5:measures}
 M_r(S)=\colim_{b>0}\underline{K_{r,b}(S)},
 \qquad M_{<p}(S)=\colim_{0<r<p}M_r(S).
\end{equation}
Addition and scalar multiplication are continuous on bounded stages:
addition takes $(b,b')$ to $b+b'$, and a scalar of magnitude at most
$a$ takes $b$ to $a^rb$. These facts define the condensed real module
structure. For $r<r'<1$, the inequality
\[
 \sum_s|\mu_i(s)|^{r'}
 \le\left(\sum_s|\mu_i(s)|^r\right)^{r'/r}
\]
gives the transition $M_r(S)\to M_{r'}(S)$ in
\eqref{eq5:measures}. The construction is independent of the chosen
cofinal system of quotients and is functorial for continuous maps
of light profinite sets. Dirac measures give the canonical map
\[
 \R[S]\longrightarrow M_r(S)\longrightarrow M_{<p}(S).
\]

\begin{lemma}[Atomic presentation of bounded real measures]
\label{lem5:atomic}\leavevmode\par\nobreak
Every $\mu\in M_r(S)$ with $\sum_{s\in F}|\mu_F(s)|^r\leq B$
on every finite quotient, where $0<r<1$, admits a presentation
\[
 \mu=\sum_{i\geq1}\alpha_i[s_i],\qquad
 \sum_i|\alpha_i|^r\leq B,
 \qquad |\alpha_i|\leq(B/i)^{1/r}.
\]
The corresponding bounded measure space is a compact Hausdorff
image of a compact metrizable parameter space of these presentations.
\end{lemma}
\begin{proof}
The case $S=\varnothing$ is immediate; assume $S$ nonempty.
Let $K_B$ be the closed subset of
$\prod_{i\geq1}[-(B/i)^{1/r},(B/i)^{1/r}]$ defined by
$\sum_i|\alpha_i|^r\leq B$. The map
$K_B\times S^{\N_{>0}}$ to the inverse limit of real measure
spaces is continuous: its tails have total variation at most
$\sum_{i>N}(B/i)^{1/r}$, which tends to zero uniformly.
Combining equal labels never increases the $r$-variation.
For any finite collection of quotient conditions, pass to a common
refinement $F$. List the finitely many coefficients of $\mu_F$ in
decreasing absolute value and choose lifts of their labels to $S$.
The resulting padded sequence belongs to $K_B$ and satisfies those
conditions. Compactness gives a simultaneous presentation for all
quotients. The same construction shows surjectivity of the displayed
compact parameter map.
\end{proof}

\subsection{Strict plasmatic completeness}

\begin{proposition}\label{prop5:strict-completeness}
If $0<t<1/2$ and $2t^r<1$, then $M_r(S)$ is
$(t,t)$-plasmatic. Consequently $M_{<p}(S)$ is
$(t,t)$-plasmatic whenever $2t^p<1$.
\end{proposition}
\begin{proof}
Let $x=(x_w)$ be a parametrized null family in $M_r(S)$, with light
profinite parameter space $K$. The morphism from the compact space
$K\times\mathscr{W}^*$ factors through one bounded stage $K_{r,b}(S)$.
This factorization follows from the compactness of representables
for filtered colimits on the light profinite site; finite local
factorizations can be absorbed into one stage. Define
\begin{equation}\label{eq5:tree-inverse}
 y_w=\sum_{v\in\mathscr{W}}t^{|v|}x_{wv}.
\end{equation}
The series is absolutely convergent in total variation, uniformly
on the parameter space: each $x_w$ has variation at most $b^{1/r}$
and $\sum_{n\ge0}2^nt^n<\infty$. Subadditivity bounds its
$r$-variation by
\[
 b\sum_{n\ge0}2^nt^{nr}=\frac b{1-2t^r}.
\]
This remains true on every finite quotient, so the whole output
family takes values in the single stage $K_{r,b/(1-2t^r)}(S)$.

For continuity and nullness, truncate \eqref{eq5:tree-inverse} at
$|v|\le n$. Each truncated sum is a continuous family on
$K\times\mathscr{W}^*$ vanishing at infinity, since concatenation extends
continuously to the pointed compactifications. The omitted tail
has uniformly small total variation. Its pushforward to every
finite quotient therefore tends uniformly to zero. The inverse-limit
topology on the bounded target stage proves joint continuity,
including at $\infty$. This uses the topology defined in
\eqref{eq5:measurestage} and does not assert convergence in an $r$-norm topology.

Splitting words into the root and their two first branches gives
$y_w-t y_{w0}-t y_{w1}=x_w$. For uniqueness, a homogeneous solution
in a bounded stage satisfies
\[
 y_w=t^n\sum_{|v|=n}y_{wv}.
\]
Its $r$-variation on any finite quotient is at most
$b(2t^r)^n$, hence it is zero. These identities hold on all
parametrized families and define the inverse condensed morphism.
Internal projectivity of $P$ identifies this calculation with derived
completeness.

If $2t^p<1$, choose $r<r'<p$. Then $2t^{r'}<1$ whenever
$r'$ is sufficiently close to $p$.
Such $r'$ are cofinal among exponents below $p$. The first assertion
and closure under filtered colimits give the last assertion.
\end{proof}

The integral construction below proves the converse comparison:
when the exponent reaches the branching threshold, the Dirac map
becomes an equivalence after plasmatic completion. Its proof uses
coefficient support bounds in addition to coefficient size bounds.

\subsection{Integral coefficient and measure modules}\label{sec5e:integral}

Fix $1<\beta<2$. For $\rho>1/2$, put
\[
 A_\rho=\left\{\sum_{n\geq0}a_nT^n\in\Z[[T]]:
              \sum_{n\geq0}|a_n|\rho^n<\infty\right\},\qquad
 A=\colim_{\rho\downarrow1/2}A_\rho.
\]
The condensed topology is the filtered union of the compact
coefficientwise subsets on which the displayed sum is bounded.
The radii $1/2<\rho<1/\beta$ are cofinal and suffice below.
In particular, $A$ consists of power series with nonnegative powers;
no inversion of $T$ is used.

For $b,C>0$, let $H_{\rho,\beta;b,C}(S)$ be the inverse limit,
over finite quotients $\pi:S\twoheadrightarrow F$, of the sets of
integer measure series $h=\sum_{n\geq0}\mu_nT^n$ satisfying
\begin{equation}\label{eq5e:Hbounds}
 |\supp(\mu_n)|\leq C\beta^n,\qquad
 \sum_{n\geq0}\|\mu_n\|_{\mathrm{TV}}\rho^n\leq b.
\end{equation}
All transition maps are pushforward of measures. Set
\[
 H_{\rho,\beta}(S)=\colim_{b,C}H_{\rho,\beta;b,C}(S),\qquad
 H_\beta(S)=\colim_{\rho\downarrow1/2}H_{\rho,\beta}(S).
\]
The coefficient-envelope presentation used in the resolution below
replaces weighted summability at radius $\rho$ by the bounds
$|a_n|\leq b\rho^{-n}$, or
$\|\mu_n\|_{\mathrm{TV}}\leq b\rho^{-n}$, respectively.
These are equivalent presentations after taking the full union over
$\rho>1/2$, rather than identical bounded sets at a fixed radius.
Indeed, weighted summability implies the corresponding envelope;
an envelope at $\rho$ implies weighted summability at every
$1/2<\sigma<\rho$, with bound $b/(1-\sigma/\rho)$.
The support bound is preserved by this change of radius.
The resulting ind-compact presentations are therefore mutually
cofinal and define the same light condensed modules $A$ and $H_\beta(S)$.
The bounded sets in \eqref{eq5e:Hbounds} are light profinite: each
integer coefficient on a finite quotient has finitely many possible
values, and the support and partial-sum inequalities are closed.
The inverse limits are countable because $S$ is light profinite.
Moreover, a coefficient with at most $m$ atoms on every finite
quotient is an integer atomic measure on $S$ with at most $m$ atoms.
Indeed, such measures of bounded total variation form the compact
image of $S^m$ times a finite set of integer coefficient vectors;
the finite-quotient conditions have the finite intersection property.
Thus one may equivalently use actual integer atomic measures on $S$
in \eqref{eq5e:Hbounds}.

Addition enlarges $b$ and $C$. Multiplication by $a\in A$ also maps
each bounded source into a bounded target, after decreasing the
radius if needed. For the support bound, convolution gives
\[
 \left|\supp\left(\sum_{k=0}^na_k\mu_{n-k}\right)\right|
 \leq C\sum_{j=0}^n\beta^j
 \leq \frac{C\beta}{\beta-1}\beta^n;
\]
the weighted total-variation bound follows from multiplication of
absolutely summable series. These operations are continuous on the
bounded sets. Hence $H_\beta(S)$ is a light condensed $A$-module.
Finite sums $\sum_i a_i[s_i]$ define a canonical morphism
$A[S]\longrightarrow H_\beta(S)$.

\subsection{Evaluation and the real measure quotient}\label{sec5e:evaluation}

Fix $0<t<1/2$ and write
\begin{equation}\label{eq5e:exponents}
 p_\rho=\frac{\log\beta}{\log(\beta\rho/t)},\qquad
 p_\beta(t)=\frac{\log\beta}{\log(\beta/(2t))}.
\end{equation}
Then $p_\rho\uparrow p_\beta(t)$ as $\rho\downarrow1/2$.
Evaluation is coefficientwise on every finite quotient:
\[
 \operatorname{ev}_t\left(\sum_n\mu_nT^n\right)=\sum_n t^n\mu_n.
\]

\begin{lemma}[Evaluation bound]\label{lem5e:evaluation-bound}
For $p_\rho<q<p_\beta(t)$, evaluation maps
$H_{\rho,\beta;b,C}(S)$ continuously into a bounded subset of
$M_q(S)$. Consequently it induces a morphism
$H_\beta(S)\to M_{<p_\beta(t)}(S)$.
\end{lemma}
\begin{proof}
On a finite quotient $F$, subadditivity of the $q$th power and
the support estimate give
\begin{align*}
 \sum_{s\in F}\left|\sum_n t^n\mu_n(s)\right|^q
 &\leq\sum_n t^{nq}|\supp\mu_n|^{1-q}
                         \|\mu_n\|_{\mathrm{TV}}^q\\
 &\leq C^{1-q}b^q\sum_{n\geq0}
             \bigl[\beta^{1-q}(t/\rho)^q\bigr]^n.
\end{align*}
The ratio is less than $1$ exactly when $q>p_\rho$.
The estimate is uniform in $F$. The series converges uniformly on
bounded source pieces in the ordinary total-variation topology,
since $t<\rho$, proving continuity. Choosing $q$ in the indicated
interval proves the last assertion.
\end{proof}

\begin{lemma}[Principal scalar evaluation kernel]\label{lem5e:scalar}
There is $f_t\in A$ with $f_t(0)=1$ such that
\[
 0\longrightarrow A\xrightarrow{\ f_t\ }A
   \xrightarrow{\operatorname{ev}_t}\R\longrightarrow0
\]
is exact in light condensed abelian groups. One may choose $f_t$
holomorphic on a disc of radius greater than $1/2$, with $t$ its
only zero on a slightly smaller closed disc and that zero simple.
\end{lemma}
\begin{proof}
The generator construction in the proof of Harbater's theorem,
as given in \cite[Theorem~7.1]{AG}, supplies such a series
$f_t\in1+T\Z[[T]]$ for a closed disc of radius $r_0>1/2$.
Although the cited theorem is stated for Laurent series, its
generator has no negative powers. Formal division by $f_t(0)=1$
preserves integral power-series coefficients. If $h(t)=0$,
the quotient $h/f_t$ is holomorphic across $t$ and therefore
belongs to $A$.

Here are the uniform bounds needed for the condensed statement.
Suppose $\sum_n|h_n|\rho^n\leq b$ and $h(t)=0$.
Choose $1/2<\sigma<u<\min(\rho,r_0)$. On $|z|=u$,
$|h(z)/f_t(z)|\leq b/\min_{|z|=u}|f_t(z)|$.
Cauchy's coefficient estimate gives
$\sum_n|(h/f_t)_n|\sigma^n\leq Cb$, with $C$ independent
of $h$. Formal division is continuous coefficientwise, so it
identifies the kernel as a condensed subobject.
Every bounded real interval has uniformly bounded greedy
$t$-expansions with integral digits and no negative powers:
take an integer part at degree zero, then successively truncate
the remainder divided by $t^n$ towards zero. The later digits
have absolute value at most $1/t$. Their series lie in one
bounded $A$-piece. The closed evaluation relation over the
interval is compact and surjective, hence admits local lifts
after a light profinite cover. This proves sheaf surjectivity.
Finally, multiplication by $f_t$ is injective because its
constant coefficient is $1$.
\end{proof}

\begin{theorem}[Integral evaluation exact sequences]
\label{thm5e:evaluation}
There are functorial exact sequences of light condensed $A$-modules
\begin{align}
 0&\longrightarrow A[S]\xrightarrow{\ f_t\ }A[S]
       \longrightarrow\R[S]\longrightarrow0,
       \label{eq5e:free-evaluation}\\
 0&\longrightarrow H_\beta(S)\xrightarrow{\ f_t\ }H_\beta(S)
       \xrightarrow{\operatorname{ev}_t}M_{<p_\beta(t)}(S)
       \longrightarrow0.
       \label{eq5e:measure-evaluation}
\end{align}
On the real targets, $T$ acts by $t$.
\end{theorem}
\begin{proof}
The first sequence follows from Lemma~\ref{lem5e:scalar} by
tensoring with the flat free condensed module $\Z[S]$.
For the second sequence, Lemma~\ref{lem5e:evaluation-bound}
constructs the evaluation morphism, and injectivity of $f_t$
again follows from formal coefficients.

We first prove the kernel assertion with uniform bounds.
Let $h=\sum_n\mu_nT^n$ lie in a piece
$H_{\rho,\beta;b,C}(S)$ and have evaluation zero.
Formal division gives $g=h/f_t$ with integral coefficients and
\[
 \supp(g_n)\subseteq\bigcup_{j=0}^n\supp(\mu_j),\qquad
 |\supp(g_n)|\leq\frac{C\beta}{\beta-1}\beta^n.
\]
Choose $1/2<\sigma<u<\min(\rho,r_0)$ as above.
For each finite quotient $F$, the $\ell^1(F)$-valued function
$h_F(z)/f_t(z)$ is holomorphic across $t$, since $h_F(t)=0$.
Its norm on $|z|=u$ is at most $Cb$, with $C$ independent
of $F$. The Banach-valued Cauchy integral formula gives $\|(g_n)_F\|_{\mathrm{TV}}\leq Cb u^{-n}$.
Thus
\[
 \sum_n\|(g_n)_F\|_{\mathrm{TV}}\sigma^n
 \leq \frac{Cb}{1-\sigma/u}
\]
uniformly in $F$. This places $g$ in one bounded $H_\beta$
piece. Each coefficient of $g$ is a fixed finite integral linear
combination of the coefficients of $h$, so division is continuous
on bounded pieces and compatible with every finite quotient.
It is therefore a genuine inverse on the condensed kernel.

For surjectivity, fix $0<r<p_\beta(t)$ and a bounded
$M_r$-piece of $r$-variation at most $B$.
Choose $1/2<\rho<1/\beta$ so close to $1/2$ that $r<p_\rho$.
Put
\[
 \lambda=\frac{t}{\rho\beta}\in(0,1),\qquad
 \delta=\frac{\lambda^{-r}}{\beta}<1.
\]
By Lemma~\ref{lem5:atomic}, write
$\mu=\sum_i\alpha_i[s_i]$ with $\sum_i|\alpha_i|^r\leq B$.
For each nonzero $\alpha_i$, start its greedy $t$-expansion at
the least integer $n_i\geq0$ with $|\alpha_i|\geq\lambda^{n_i}$.
Before $n_i$, set its digits to zero; from $n_i$ onwards,
truncate the remainder divided by $t^n$ towards zero.
The remainders tend to zero and give
$\alpha_i=\sum_{n\geq0}d_{i,n}t^n$ with integral digits.
At degree $n\geq1$, at most $B\lambda^{-nr}$ atoms have
started. The first digit at that degree satisfies
\[
 |d_{i,n}|\leq\lambda^{-1}(\rho\beta)^{-n},
\]
and every later digit satisfies $|d_{i,n}|\leq1/t$.
Since $\rho\beta<1$, all digits at degree $n\geq1$ are bounded
by $C_0(\rho\beta)^{-n}$, where $C_0$ depends only on $t,\rho,\beta$.

Define $\mu_n=\sum_i d_{i,n}[s_i]$. Each sum is finite, and
\[
 |\supp(\mu_n)|\leq B\lambda^{-nr}\leq B\beta^n
 \quad(n\geq1),\qquad
 \sum_{n\geq1}\|\mu_n\|_{\mathrm{TV}}\rho^n
 \leq C_0B\sum_{n\geq1}\delta^n.
\]
At degree zero, the support is at most $B$ and the total
variation is at most $\sum_i|\alpha_i|\leq B^{1/r}$.
Hence $h=\sum_n\mu_nT^n$ belongs to a single bounded
$H_{\rho,\beta}$-piece, uniformly for the whole bounded
$M_r$-piece, and evaluates to $\mu$. Absolute convergence
justifies the exchange of the two sums.

These pointwise choices yield sheaf surjectivity without
requiring the greedy digits to vary continuously. Indeed,
inside the product of the bounded source piece and the bounded
target piece, the relation $\operatorname{ev}_t(h)=\mu$ is
closed and its projection to the target is surjective.
Both spaces are compact metrizable. After pullback along a
light profinite test space, the resulting compact metrizable
relation admits a surjection from a light profinite space.
Its projection is a cover of the test space and supplies a
continuous local lift to the source. Since bounded pieces
exhaust $M_{<p_\beta(t)}(S)$, this proves exactness of
\eqref{eq5e:measure-evaluation} in light condensed modules.
The canonical maps in both sequences commute with pushforward along
continuous maps of \(S\), so the sequences are functorial.
The greedy lifts are auxiliary choices used to prove surjectivity.
\end{proof}

\begin{remark}\label{rem5e:endpoint-exponent}
The function $p_\beta(t)$ increases with $\beta$ and satisfies
\[
 \lim_{\beta\uparrow2}p_\beta(t)
 =\frac{\log2}{\log(1/t)}=:p(t),\qquad 2t^{p(t)}=1.
\]
Thus $\colim_{\beta\uparrow2}M_{<p_\beta(t)}(S)=M_{<p(t)}(S)$.
The quotient identification in
\eqref{eq5e:measure-evaluation} is canonical; the atomic
presentations and greedy expansions are used only to verify
surjectivity on bounded pieces.
\end{remark}

\subsection{The integral comparison. I. Exactness of the resolutions}\label{sec5c:resolution}

Fix \(1<\beta<2\) and a light profinite set \(S\). Use the coefficient envelopes of Section~\ref{sec5e:integral}, with variation bounded by \(Ca^j\) for some \(1<a<2\). Write \(L_T\) for derived \((T,T)\)-plasmatic completion over \(R=\Z[T]\).
Define \(H_{\mathrm{poly}}(S)\) by replacing the support bound in
\(H_\beta(S)\) by \(C(j+1)^d\) for some integer \(d\ge0\), keeping
the same variation bound.

\begin{theorem}\label{thm5:integral-comparison}
For \(1<\beta<2\) and every light profinite \(S\), the canonical maps
\[
 L_T(A[S])\longrightarrow L_T(H_{\mathrm{poly}}(S))
           \longrightarrow L_T(H_\beta(S))
\]
are equivalences.
\end{theorem}

We prove the comparison \(M=A[S]\to N\) simultaneously for
\(N=H_\beta(S)\) and \(N=H_{\mathrm{poly}}(S)\).
In Part~I we resolve both modules by ordered tuples of infinite binary
sequences. In Part~II we read their prefixes to construct the maps
in Theorem~\ref{thm4:faces}. A random sequence has a prescribed prefix of length
\(m\) with probability \(2^{-m}\). Shifting a coefficient back \(m\)
degrees costs \(a^m\) in the variation bound, leaving the decaying
factor \((a/2)^m\).

\paragraph{\textit{The terms.}}
Let \(K=\{0,1\}^{\N}\). In cohomological degree \(-p\), \(p\ge0\),
take arrays
\[
 z=\sum_{j\ge0}T^j\sum_{s,\mathbf v}z_{j,s,\mathbf v}[s;\mathbf v]
       \ \in\ \prod_{j\ge0}\Z[S\times K^{p+1}]T^j .
\]
Tuples are ordered and repetitions are allowed. The face \(d_i\)
deletes coordinate \(i\) by pushforward. Set
\(\partial=\sum_{i=1}^{p+1}(-1)^{i-1}d_i\), using the empty tuple
for the augmentation. A cylinder \(U\) prescribes a finite prefix in
each coordinate. Its depth \(m\) is the sum of the prefix lengths.
Write
\[
 v_{j,s}(U)=\sum_{\mathbf v\in U}|z_{j,s,\mathbf v}|,\qquad
 n_j(U)=\#\{s:v_{j,s}(U)>0\}.
\]
Take the union over \(C\ge1,\ 1<a<2,\ \beta<\lambda<2\).
Require total variation at most \(Ca^j\) in degree \(j\), and for
every cylinder \(U\) require
\begin{align}
 \sum_{\beta^j\le b\lambda^m} n_j(U)&\le Cb
       &&(b=1,2,\ldots),\label{eq5c:counts}\\
 \sum_{j,s}\min\{1,\,2^m a^{-j}v_{j,s}(U)\}&\le C .
       \label{eq5c:mass}
\end{align}
The first inequality counts labels over an initial range of degrees.
For instance, \(b=1\) includes every \(j\le m\) because \(\lambda>\beta\).
In the second, call a pair \((j,s)\) exceptional if
\(2^m a^{-j}v_{j,s}(U)\ge1\). There are at most \(C\) exceptional
pairs \emph{in all degrees together}. The remaining variation in each
degree \(j\) is at most \(Ca^j2^{-m}\).

These conditions define \(N^{-p}\) for \(N=H_\beta(S)\).
For \(H_{\mathrm{poly}}(S)\) also require \(n_j(\mathrm{all})\le C(j+1)^d\).
The submodule \(M^{-p}\subset N^{-p}\) is obtained by imposing a bound
of \(C\) distinct \(S\)-labels over the whole array. All bounds apply uniformly on compact families, though the labels
may vary.

\begin{lemma}[Finite-label factorization]\label{lem5c:finite-labels}
Fix \(C\ge1\), \(1<a<2\), and an integer \(\ell\ge0\). In the
coefficientwise compact space of integral series
\(h=\sum_{j\ge0}\mu_jT^j\) on \(S\) with
\(\|\mu_j\|_{\mathrm{TV}}\le Ca^j\), the locus \(F\) defined by
\[
 \left|\bigcup_{j\ge0}\supp(\mu_j)\right|\le\ell
\]
is closed. Under evaluation as measure series, its condensation
identifies with a bounded subobject of \(A[S]\). In particular, a
continuous family over a light profinite test space satisfying these
uniform bounds factors through this single stage of \(A[S]\).
\end{lemma}

\begin{proof}
If \(\ell=0\) or \(S=\varnothing\), the locus consists of zero.
Otherwise let
\[
 E=\prod_{j\ge0}\bigl([-Ca^j,Ca^j]\cap\Z\bigr).
\]
This is a light profinite scalar stage of \(A\). For any
\(1/2<\rho<1/a\), its weighted variation at radius \(\rho\) is
bounded by \(C/(1-\rho a)\). The map
\[
 S^\ell\times E^\ell\longrightarrow
 \left\{\sum_j\mu_jT^j:\|\mu_j\|_{\mathrm{TV}}\le\ell Ca^j\right\},
 \qquad ((s_\nu),(a_\nu))\longmapsto\sum_{\nu=1}^{\ell}a_\nu[s_\nu]
\]
is continuous on every coefficient and finite quotient of \(S\).
Restrict the domain to the closed preimage of the envelope \(Ca^j\).
Its image is exactly \(F\). Every presentation uses at most \(\ell\)
labels. Conversely, list the distinct labels of a member of \(F\)
and take their scalar coefficient series, which lie in \(E\).
Zero terms pad the presentation to length \(\ell\). Thus \(F\) is
compact and closed, and the restricted presentation map is a
light profinite cover of \(F\).

The map \(A[S]\) to measure series is injective as a morphism of
condensed modules. Indeed, sections of \(A[S]\) locally admit finite
presentations. For a presentation that evaluates to zero, the
finitely many partitions of its positions give closed loci on the
test space where labels agree within each block and the sum of the
scalar series in that block is zero. These loci cover the test
space by taking the partition into equal labels at each point.
They form a finite jointly surjective cover on which the section
vanishes in \(A[S]\).

Consequently, the presentations over the cover of \(F\) agree in
\(A[S]\) on overlaps, since they give the same measure series.
They descend to a map \(\underline F\to A[S]\) whose composite with
evaluation is the inclusion of \(\underline F\). Pulling back along
a family in \(F\) gives the asserted factorization.
\end{proof}

\paragraph{\textit{The augmentations and compact stages.}}
At the empty tuple the count bound is equivalent, up to constants,
to \(n_j\le C\beta^j\) by geometric summation and \(b=\lceil\beta^j\rceil\).
The second bound follows from any envelope \(C_0a_0^j\) by taking
\(a_0<a<2\). Thus the upper augmentation term is \(N\).
The finite-label term is \(A[S]\) by Lemma~\ref{lem5c:finite-labels}.
Conversely, finite presentations in \(A[S]\) give series satisfying
some uniform envelope and total label bound locally on the test space.

The bounds are preserved by faces, since the preimage of a cylinder
inserts an empty prefix. They weaken under the \(T\)-shift.
Increasing \(C,a\) and decreasing \(\lambda\) gives a filtered system,
and subadditivity gives addition after enlarging \(C\). At fixed bounds
the stages are light profinite. Indeed, bounded integral measures on
\(S\times K^{p+1}\) form a light profinite space. The conditions are
closed in the product over \(j\), since any violation is detected in
finitely many degrees on finite clopen quotients refining the specified
prefixes. Collisions can only decrease the bounds, and a sufficiently
fine quotient separates the finitely many atoms involved.

\begin{proposition}[Uniform filling]\label{prop5c:exactness}
The augmentations \(M^\bullet\to M\) and \(N^\bullet\to N\)
are resolutions in light condensed \(R\)-modules.
\end{proposition}
\begin{proof}
Fix a cycle in degree \(-p\), allowing \(p=-1\) for the augmentation.
For each occurring pair \((j,s)\) independently choose a sequence \(u_{j,s}\)
of fair independent bits. In degree \(j\) prepend it by
\[
 h[s;v_1,\ldots,v_{p+1}]=[s;u_{j,s},v_1,\ldots,v_{p+1}].
\]
Using the same sequence for all tuples at \((j,s)\) gives
\(\partial h+h\partial=1\) by cancellation of all faces except the
first. The cone preserves variation and the labels in each degree.
We show that one choice satisfies both cylinder estimates uniformly.

Choose \(a<a'<2\) and \(\beta<\lambda'<\lambda\), and put
\(q=\max\{a/a',\lambda'/\lambda\}<1\). Fix an old cylinder of depth
\(r\) and a prefix of length \(t\) in the new slot. Put \(m=r+t\).
Each old pair is retained independently with probability \(2^{-t}\).

\smallskip\noindent
\emph{Counts.} Set \(x=b(\lambda')^m/\lambda^r\).
If \(x<1\), the old bound with \(b=1\) already gives at most \(C\)
pairs. Otherwise use \eqref{eq5c:counts} with \(\lceil x\rceil\).
In this second case the expected new count is at most
\[
 2C\,2^{-t}x=2Cb(\lambda'/\lambda)^m(\lambda/2)^t\le 2Cq^m b .
\]

\noindent\emph{Variation.}
The new count bound with \(b=1\) will control all pairs with \(j<m\),
since \(\beta<\lambda'\). Omit also the at most \(C\) old exceptional pairs. For each remaining pair the
expected new summand is at most
\[
 2^{-t}2^m(a')^{-j}v_{j,s}(U)
   =(a/a')^j\,2^r a^{-j}v_{j,s}(U)
   \le q^m\,2^r a^{-j}v_{j,s}(U),
\]
where \(U\) is the old cylinder. The expected remaining sum is at most
\(Cq^m\).

\smallskip\noindent
\emph{One choice for all cylinders.}
In both estimates the random sum \(Y\) has independent summands in
\([0,1]\) and mean at most \(2Cq^m b\), with \(b=1\) for variation.
For \(\theta=1+m\log(1/q)\), the inequality
\(e^{\theta x}\le1+(e^\theta-1)x\) on \([0,1]\) gives
\[
 \Pr(Y>Lb)\le e^{-\theta Lb}\,\mathbb E e^{\theta Y}
      \le \exp\bigl((2eC-\theta L)b\bigr)
      \le e^{-D(m+1)b}
\]
for any fixed \(D>0\) upon choosing \(L\) large enough. For infinite
sums use monotone convergence. There are
\(\binom{m+p+1}{p+1}2^m\) cylinders of depth \(m\).
Summing the last bound over these cylinders, \(m\ge0\), and
\(b\ge1\), with one extra copy at \(b=1\), gives less than one for
large \(D\). Taking \(L\ge C\), the omitted pairs cost at most
\(L+C\), so the bound \(2L+C\) works for every cycle in the stage.

Over a compact stage of cycles the closed relation \(\partial y=z\)
with \(y\) in the enlarged stage is therefore surjective onto the
cycle stage. It gives a profinite cover with a tautological filling,
which proves condensed exactness.
\end{proof}

\subsection{The integral comparison. II. The homotopy lift}\label{sec5c:lifting}

Put \(Q=N/M\) and \(D^\bullet=N^\bullet/M^\bullet\).
The inclusions are degreewise monic, so the augmentation
\(\epsilon:D^\bullet\to Q\) is a quasi-isomorphism.
Let \(X\) be the one-point compactification of the finite binary words.
Take \(P=R[X]/R[\infty]\) and \(B=[P\xrightarrow{\tau}P]\) for
the parameters \((T,T)\), pointed by \(b=e_{\varnothing}\).
By Theorem~\ref{thm:internal-P} and the discussion following it,
\(P\) is flat, internally projective and internally compact. In the
notation of Section~\ref{sec4:faces},
\[
 A_n(Q)=\underline{\operatorname{Hom}}_R(P^{\otimes n},Q)
\]
is the module of families on \(X^n\) in \(Q\) vanishing whenever a
slot equals \(\infty\).
In slot \(i\), let \(e_i\) evaluate at the empty word and let
\(D_i\) be the tree difference
\[
 (D_i f)(\mathbf w)=f(\mathbf w)-T f(\mathbf w^{i,0})
                                   -T f(\mathbf w^{i,1}),
\]
where \(\mathbf w^{i,\nu}\) appends \(\nu\) in slot \(i\).

\begin{lemma}[Prefix evaluation]\label{lem5c:words}
There are \(R\)-linear maps \(w_p:D^{-p}\to A_{p+1}(Q)\)
with
\[
 D_iw_p=0\quad(p\ge0),\qquad e_iw_p=w_{p-1}d_i\quad(p\ge1),\qquad
 e_1w_0=\epsilon .
\]
\end{lemma}
\begin{proof}
For an input \(z\in N^{-p}\) and a tuple \(\mathbf w\) of finite words of total length \(m\) with cylinder \(U\),
write
\[
 z_U=\sum_j T^j\sum_s\left(\sum_{\mathbf v\in U}z_{j,s,\mathbf v}\right)[s].
\]
We want to shift \(z_U\) back \(m\) degrees modulo finite support.
Write \(x\equiv y\) if \(x-y\) uses only finitely many \(S\)-labels
in total, with a uniform bound on families. For continuous families
in \(N\), Lemma~\ref{lem5c:finite-labels} makes this equality modulo
\(M\). Multiplying both sides by any common power of \(T\) preserves
and reflects the label bound.

\smallskip\noindent
\emph{Representatives.} We represent the required class by a series \(y=\sum_k y_kT^k\) in
\(N\) satisfying
\begin{equation}\label{eq5c:representative}
 T^m y\equiv z_U,\qquad
 \|y_k\|_{\mathrm{TV}}\le C a^k(a/2)^m .
\end{equation}
Discard the exceptional pairs for \(U\). Every surviving nonzero
pair has \(2^m<a^j\) by integrality, so \(k=j-m\ge0\).
Place its contribution in degree \(k\). By \eqref{eq5c:mass},
\[
 \|y_k\|_{\mathrm{TV}}\le
 \sum_{s:\,2^m a^{-j}v_{j,s}(U)<1}v_{j,s}(U)
 \le Ca^j2^{-m}=Ca^k(a/2)^m .
\]
By \eqref{eq5c:counts} with
\(b=\lceil\beta^k\rceil\), the support is at most \(2C\beta^k\), since
\(\beta^{k+m}\le b\lambda^m\). Polynomial support is also preserved,
as \(k>(1-\log_2 a)j\) for surviving pairs.

\smallskip\noindent
\emph{Descent.} For families, take the relation of all \(y\) satisfying
\eqref{eq5c:representative} in the indicated
compact stage of \(N\), allowing at most \(C\) labels in the error.
Prescribe \(y=0\) on the infinity faces. The relation is closed over
the input stage times \(X^{p+1}\). At finite words this follows from
Lemma~\ref{lem5c:finite-labels} applied to \(T^m y-z_U\) at fixed
finite words. At infinity the factor \((a/2)^m\) forces each fixed
coefficient to vanish eventually, giving convergence to zero in the
coefficientwise topology of the fixed compact output stage.
The projection is surjective, so it gives a profinite cover.
On overlaps any two representatives differ on at most \(2C\) labels,
by applying the bound to their shifted difference at finite words.
The unshifted difference is a continuous family in a common envelope
and vanishes on the infinity faces. Lemma~\ref{lem5c:finite-labels}
therefore identifies the two classes in \(Q\). This defines the family
\([y]\) on \(N^{-p}\) by descent. Once it factors through \(D^{-p}\),
as checked below, its formula is
\[
 w_p(\bar z)(\mathbf w)=[y]\in Q .
\]
The same uniqueness on common refinements gives compatibility when
the bounds are enlarged.

\smallskip\noindent
\emph{The identities.} Work with representatives on a common cover.
At finite words multiply pointwise by \(T^m\) to count error labels.
For example, splitting \(U\) in slot \(i\) into \(U_0,U_1\) gives
\[
 T^m(y_U-Ty_{U_0}-Ty_{U_1})\equiv z_U-z_{U_0}-z_{U_1}=0 .
\]
The unshifted difference \(y_U-Ty_{U_0}-Ty_{U_1}\) is a continuous
\(N\)-family, zero on the infinity faces, with at most \(3C\) labels
per member. Lemma~\ref{lem5c:finite-labels} makes it an \(M\)-family.
This argument uses no
continuity of \(z_U\) at infinity. The same test gives additivity and
\(T\)-linearity from those of \(z_U\). For an input in \(M^{-p}\),
the series \(z_U\) uses a uniformly bounded number of labels.
By \eqref{eq5c:representative}, \(y\) then has uniformly bounded
label count across all degrees. The lemma shows that its class
vanishes, so the map factors through the condensed quotient \(D^{-p}\).
An empty prefix sums out its coordinate, giving the two root identities.
Thus all identities hold as morphisms of condensed modules.
\end{proof}

\begin{proof}[Proof of Theorem~\ref{thm5:integral-comparison}]
By Lemma~\ref{lem5c:words} the quotient resolution \(D^\bullet\to Q\)
satisfies \eqref{eq4:faces}. Theorem~\ref{thm4:faces} therefore gives
\(L_TQ=0\). Exactness makes \(L_T(M)\to L_T(N)\) an equivalence for
both \(N=H_{\mathrm{poly}}(S)\) and \(N=H_\beta(S)\). The two maps
from \(M=A[S]\) are compatible with the inclusion of the first target
into the second, so the result follows by two-out-of-three.
\end{proof}

\subsection{Passage to real coefficients}

Write $L_t$ for completion over $\R$ for the diagonal parameters
$(t,t)$, where $0<t<1/2$. Put
\[
 p_\beta(t)=\frac{\log\beta}{\log(\beta/(2t))},
 \qquad p_0(t)=\frac{\log2}{\log(1/t)}.
\]
Then $p_\beta(t)$ increases to $p_0(t)$ as $\beta\uparrow2$ and
$2t^{p_0(t)}=1$.

\begin{proposition}\label{prop5:individual-comparison}
For $0<q\le p_0(t)$, the Dirac map induces an equivalence
\[
 L_t(\R[S])\xrightarrow{\sim}L_t(M_{<q}(S)).
\]
\end{proposition}
\begin{proof}
First take $q=p_\beta(t)$. Multiplication by the power series $f_t$
of the evaluation theorem gives a commutative diagram with exact rows
\[
\begin{array}{ccccccccc}
0&\longrightarrow&A[S]&\xrightarrow{f_t}&A[S]&\longrightarrow&\R[S]&\longrightarrow&0\\
 &&\downarrow&&\downarrow&&\downarrow\\
0&\longrightarrow&H_\beta(S)&\xrightarrow{f_t}&H_\beta(S)&\longrightarrow&M_{<p_\beta(t)}(S)&\longrightarrow&0.
\end{array}
\]
Both middle vertical arrows become equivalences under $L_T$ by
Theorem~\ref{thm5:integral-comparison}. Exactness of completion gives
the same conclusion for the induced map on cofibers.

These quotient modules are real modules with $T$ acting by $t$.
Write $R_0=\Z[T]$ and let $\operatorname{Res}_t$ denote restriction
of scalars along $R_0\to\R$, $T\mapsto t$. Let $B_T$ and $B_t$ be
the tree cofibers over $R_0$ and $\R$, respectively. By specialization,
$B_t\simeq\R\otimes_{R_0}B_T$. For any $X\in\D(\R^{\mathrm{cond}})$,
the internal tensor--Hom adjunction gives
\[
 \RHom_{R_0}(B_T,\operatorname{Res}_t X)
 \simeq\operatorname{Res}_t\RHom_\R(B_t,X).
\]
For a derived real module $Y$ we also have
$B_T\otimes_{R_0}\operatorname{Res}_t Y
\simeq\operatorname{Res}_t(B_t\otimes_\R Y)$ by associativity of
derived tensor products. With $Y=\RHom_\R(B_t,X)$ these identifications
carry the evaluation map for $B_T$ to the restriction of the evaluation
map for $B_t$. Indeed, both evaluations are adjoint to the identity on
the corresponding internal Hom. Restriction of scalars is exact and
preserves sequential colimits, which are computed on underlying
condensed complexes. Taking evaluation cofibers and iterating as in
Theorem~\ref{thm4:evaluation} therefore gives
\[
 L_T(\operatorname{Res}_t X)\simeq\operatorname{Res}_t(L_t X)
\]
naturally and compatibly with the completion units. Restriction of
scalars detects equivalences, so the cofiber comparison above gives
the desired equivalence for $q=p_\beta(t)$.

The function $\beta\mapsto p_\beta(t)$ maps $(1,2)$ onto
$(0,p_0(t))$, so this proves the assertion for every $q<p_0(t)$.
At the endpoint take the filtered colimit as $\beta\uparrow2$;
$\colim_\beta M_{<p_\beta(t)}(S)=M_{<p_0(t)}(S)$ and completion
commutes with this colimit. All maps are induced by the original
Dirac map, so the endpoint comparison is canonical.
\end{proof}

The proposition computes a comparison \emph{after} completion.
At a single parameter it does not identify the uncompleted target
$M_{<q}(S)$ with $L_t(\R[S])$. The intersection structure is what
allows the completeness estimate and this comparison to meet at the
same exponent.

\subsection{Completion for the intersection structure}

\begin{theorem}\label{thm5:main}
Let $0<c<1/2$ and $0<p<1$ satisfy $2c^p=1$. For every light
profinite set $S$, the canonical Dirac map identifies the completed
free module for the intersection analytic structure with
\[
 L_{<c}(\R[S])\simeq M_{<p}(S).
\]
This equivalence is functorial in $S$, and its right-hand side is
concentrated in degree zero.
\end{theorem}
\begin{proof}
First prove that $M_{<p}(S)$ is complete for the intersection.
Fix $0<t<c$. Then $p_0(t)<p$. The exponents
$q\in(p_0(t),p)$ are cofinal below $p$, and satisfy $2t^q<1$.
Proposition~\ref{prop5:strict-completeness} makes each $M_q(S)$
$(t,t)$-plasmatic. Their filtered colimit $M_{<p}(S)$ is therefore
$(t,t)$-plasmatic. As $t<c$ was arbitrary,
\[
 M_{<p}(S)\in\bigcap_{0<t<c}\D(\R^{\pl{t}{t}}).
\]

Next fix an exponent $0<r<p$. Choose
\[
 2^{-1/r}\le t<c.
\]
This interval is nonempty because $r<p$ and $c=2^{-1/p}$.
Then $r\le p_0(t)$, and Proposition~\ref{prop5:individual-comparison}
gives $L_t(\R[S])\simeq L_t(M_{<r}(S))$ through the Dirac map.
Since every intersection-complete object is $(t,t)$-complete,
the reflection adjunction gives
$L_{<c}L_t\simeq L_{<c}$. Hence
\[
 L_{<c}(\R[S])\xrightarrow{\sim}L_{<c}(M_{<r}(S)).
\]
Take the filtered colimit over $r<p$. The left side is a constant
diagram and the right side is $L_{<c}(M_{<p}(S))$. The first part
of the proof identifies the latter with $M_{<p}(S)$ itself.
This proves the canonical equivalence. Every construction commutes
with pushforward along continuous maps of $S$, giving functoriality.
The definition \eqref{eq5:measures} places $M_{<p}(S)$ in degree zero.
\end{proof}

\begin{remark}
The strict inequalities have distinct roles. The estimate
$2t^q<1$ makes a measure module complete at one parameter. The
comparison at that parameter applies for $q\le p_0(t)$, where
$2t^q\ge1$. Passing to all $t<c$ bridges these two ranges without
postulating any liquid analytic category in light condensed
mathematics.
\end{remark}

\subsection{Light liquid real vector spaces}

By the free module adjunction, a map of light condensed sets $S\to V$
amounts to an $\R$-linear map $\R[S]\to V$. Thus the extension
property in the introduction is condition~(2) below.

\begin{corollary}\label{cor5:light-liquid}
Let $0<p<1$ and $0<c<1/2$ satisfy $2c^p=1$. For a light condensed
real vector space $V$, the following conditions are equivalent.
\begin{enumerate}
\item $V$ is $(t,t)$-plasmatic for every $0<t<c$.
\item For every light profinite set $S$, the Dirac map
$\delta_S:\R[S]\to M_{<p}(S)$ induces an isomorphism
\[
 \operatorname{Hom}_{\R}(M_{<p}(S),V)
 \xrightarrow{\ \delta_S^*\ }
 \operatorname{Hom}_{\R}(\R[S],V).
\]
\end{enumerate}
Here the Hom groups are taken in the abelian category of light
condensed real vector spaces.
\end{corollary}
\begin{proof}
By \eqref{eq:intersection-category}, condition~(1) says that $V$ is
complete for $\R^{<c}$. Theorem~\ref{thm5:main} identifies $\delta_S$
with the completion unit of $\R[S]$. If $V$ is complete, the reflection
adjunction gives~(2) on taking $\pi_0$ of the mapping spaces, since
all three objects lie in degree zero.

Conversely, assume~(2). Choose a presentation
\[
 F_1\xrightarrow{d}F_0\xrightarrow{q}V\longrightarrow0
\]
in which each $F_i$ is a direct sum of modules $\R[S]$ for light
profinite sets $S$. Such a presentation exists because these modules
represent evaluation on the test spaces and hence form a family of
generators. Put $\widehat F_i=L_{<c}(F_i)$ and write
$\eta_i:F_i\to\widehat F_i$ for the units. Completion preserves direct
sums, so Theorem~\ref{thm5:main} identifies $\widehat F_i$ with the
corresponding direct sum of measure modules in degree zero.
By~(2), precomposition with $\eta_i$ therefore gives a bijection
\[
 \operatorname{Hom}_{\R}(\widehat F_i,V)
 \xrightarrow{\sim}\operatorname{Hom}_{\R}(F_i,V).
\]
Extend $q$ to $\widehat q:\widehat F_0\to V$ using the bijection for
$i=0$. For $\widehat d=L_{<c}(d)$ we have
$\widehat q\,\widehat d\,\eta_1=qd=0$, so the bijection for $i=1$
gives $\widehat q\,\widehat d=0$. Passing to cokernels gives maps
\[
 V\xrightarrow{\bar\eta}\operatorname{coker}(\widehat d)
 \xrightarrow{\bar q}V
\]
whose composite is the identity because $\widehat q\,\eta_0=q$.
For each $0<t<c$ the $(t,t)$-plasmatic modules are closed under
cokernels and retracts by the proof of
Proposition~\ref{prop:plasmatic-existence}. Hence $V$ satisfies~(1).
\end{proof}

\begingroup
\raggedright

\endgroup

\begin{thebibliography}{SchMO}
\bibitem[AG]{AG}
P.~Scholze, \emph{Lectures on Analytic Geometry},
2019--2020; revised version, 2026.
\href{https://arxiv.org/abs/2605.03655v1}{arXiv:2605.03655v1}.
\bibitem[AS]{AS}
D.~Clausen and P.~Scholze, \emph{Analytic Stacks},
lecture series, 2023--2024.
\href{https://people.mpim-bonn.mpg.de/scholze/AnalyticStacks.html}
{IH\'ES--MPIM}.
\bibitem[RC]{RC}
J.~E.~Rodr\'iguez Camargo, \emph{Notes on Solid Geometry}, 2026.
\href{https://arxiv.org/abs/2603.03012v1}{arXiv:2603.03012v1}.
\bibitem[SchMO]{SchMO}
P.~Scholze, answer to MathOverflow question~467433 on the Liquid
Tensor Experiment in light condensed mathematics, March~21, 2024.
\href{https://mathoverflow.net/a/467462}{MathOverflow answer~467462}.
\end{thebibliography}
\end{document}